\documentclass[12pt, reqno, twoside]{amsart}
\usepackage{amsmath, amsthm, amsopn, amssymb, microtype, enumerate}
\usepackage{mathrsfs} 
\usepackage{mathscinet}
\usepackage{bbm}
\usepackage{enumerate, tikz, etoolbox, intcalc, geometry, caption, subcaption, afterpage}
\usepackage[english]{babel}
\usepackage{float}
\usepackage[all]{xy}
\usepackage{graphicx}

\usepackage[colorlinks=true,urlcolor=blue,pdfborder={0 0 0}]{hyperref}
\hypersetup{linkcolor=[rgb]{0,0,0.6}}
\hypersetup{citecolor=[rgb]{0,0.6,0}}

\calclayout

\xyoption{dvips}
\xyoption{color}

\usepackage{color}

\title[Hyperbolic tilings from multiscale substitutions]
{Hyperbolic Tilings from Multiscale Substitutions}

\author{Yotam Smilansky}
\address{University of Manchester. Department of Mathematics. Oxford Rd, Manchester M13 9PL, United Kingdom.
	{\tt yotam.smilansky@manchester.ac.uk}
}

\author{Yaar Solomon}
\address{Ben-Gurion University of the Negev.
	Department of Mathematics.
	Beer-Sheva, 8410501, Israel. 
	{\tt yaars@bgu.ac.il}
}

\renewcommand{\AA}{\mathcal{A}}

\newcommand{\TT}{\mathcal{T}}

\renewcommand{\SS}{\mathcal{S}}

\newcommand{\HH}{{\mathbb{H}}}
\newcommand{\N}{{\mathbb{N}}}
\newcommand{\Z}{{\mathbb{Z}}}
\newcommand{\Q}{{\mathbb{Q}}}
\newcommand{\R}{{\mathbb{R}}}
\newcommand{\C}{{\mathbb{C}}}

\newcommand{\X}{{\mathbb{X}}}

\renewcommand{\AA}{{A}}
\renewcommand{\SS}{{\mathcal{S}}}

\newcommand{\dist}{\operatorname{dist}}
\newcommand{\vol}{\operatorname{vol}}

\newcommand{\diam}{\operatorname{diam}}

\newcommand{\supp}{\operatorname{supp}}

\newcommand{\Xhy}{\mathbb X_\sigma^{\mathrm{hyp}}}

\newcommand{\interior}{\operatorname{int}}
\newcommand{\freq}{\operatorname{freq}}

\newcommand{\xx}{\mathbf x}
\newcommand{\yy}{\mathbf y}
\newcommand{\zz}{\mathbf z}
\newcommand{\hyp}{\mathrm{hyp}}
\newcommand{\reg}{\mathrm{reg}}
\newcommand{\sing}{\mathrm{sing}}

\newcommand{\piG}{\pi_{G_\sigma}}
\newcommand{\piHyp}{\pi_\sigma^{\hyp}}
\newcommand{\piReg}{\pi_{\sigma,\reg}^{\hyp}}

\newcommand{\zetaG}{\zeta_{G_\sigma}}
\newcommand{\zetaHyp}{\zeta_\sigma^{\hyp}}

\newcommand {\ignore}[1]  {}

\theoremstyle{plain}
\newtheorem{thm}{Theorem}[section]
\newtheorem*{thm*}{Theorem}
\newtheorem{lem}[thm]{Lemma}
\newtheorem{prop}[thm]{Proposition}
\newtheorem*{prop*}{Proposition}
\newtheorem{cor}[thm]{Corollary}

\theoremstyle{definition}
\newtheorem{definition}[thm]{Definition}

\newtheorem{example}[thm]{Example}
\newtheorem{remark}[thm]{Remark}

\newtheorem*{remark*}{Remark}

\numberwithin{equation}{section}
\swapnumbers

\newif\ifdraft\drafttrue

\begin{document}
\begin{abstract}
We construct and study spaces of tilings of the hyperbolic upper half-space $\mathbb{H}^{d+1}$ generated by irreducible incommensurable Euclidean multiscale substitution rules in dimension $d$. Scales of Euclidean tiles are turned into heights of hyperbolic tiles, and the Euclidean substitution rules give rise to a hyperbolic tile-gluing procedure. In each resulting space of hyperbolic tilings, horizontal sections recover Euclidean multiscale tilings and Kakutani sequences of partitions, and the Euclidean translation and substitution actions become horospherical and geodesic actions, respectively.

We develop the geometric and statistical properties of these hyperbolic tilings and prove that the horospherical action is minimal, aperiodic and uniquely ergodic. With respect to the unique horospherically invariant probability measure, the horospherical action is weakly mixing, while the geodesic action is strongly mixing and has metric entropy $d$ per unit time. We establish a prime orbit theorem for the geodesic action, showing that the number of primitive regular periodic orbits of period at most $T$ is asymptotic to $e^{dT}/dT$. For substitutions of intervals, this asymptotic holds for all primitive periodic orbits.
\end{abstract}

\maketitle

\section{Introduction}

Hierarchical tilings defined by substitution rules are central in the study
of aperiodic order in Euclidean space. In this contribution we construct and study tilings of
the hyperbolic upper half-space 
\begin{equation*}
    \HH^{d+1}
    =
    \{(\xx,s):\xx\in\R^d,\ s>0\}
\end{equation*}
that arise from Euclidean \emph{multiscale} substitution rules. 
This construction provides a common hyperbolic framework for Kakutani sequences of partitions \cite{Kakutani,SmilanskyUD} and Euclidean multiscale substitution tilings \cite{SmilanskySolomon}. In dimension $d=1$, it is closely related to Kamae's work on numeration systems associated with weighted substitutions \cite{KamaeLinear,KamaeNumeration}. The hierarchies underlying the hyperbolic tilings of B\"{o}r\"{o}czky \cite{Boroczky} and Penrose \cite[Fig.~19]{Penrose} arise as commensurable special cases, while in the incommensurable setting the periodic orbit structure of the geodesic action connects these tilings with the prime orbit theory of Parry and Pollicott \cite{ParryPollicott}.

We begin with an overview of the construction, referring to Section~\ref{sec:construction} for the full details and assumptions. Given a finite set of unit-volume \emph{prototiles} in $\R^d$, a multiscale
substitution rule $\sigma$ replaces each prototile by a finite \emph{substitution patch} of translated and rescaled copies of prototiles from the set. If a tile $T$ occurring in such a patch is a translated copy of the rescaled prototile $\alpha T_j$, with $0<\alpha<1$, we define the associated \emph{hyperbolic tile} to be the prism
\begin{equation*}
    T^{\hyp}=T\times[\alpha,1]\subset \HH^{d+1}.
\end{equation*}
Then $T^\hyp$ is bounded by the horospheres
\begin{equation*}
    \mathcal H_1=\R^d\times\{1\}
    \qquad\text{and}\qquad
    \mathcal H_\alpha=\R^d\times\{\alpha\},
\end{equation*}
and so has hyperbolic height $\log(1/\alpha)$, recording the Euclidean scale $\alpha$.

\begin{figure}[ht!]
	\includegraphics[scale=0.28]{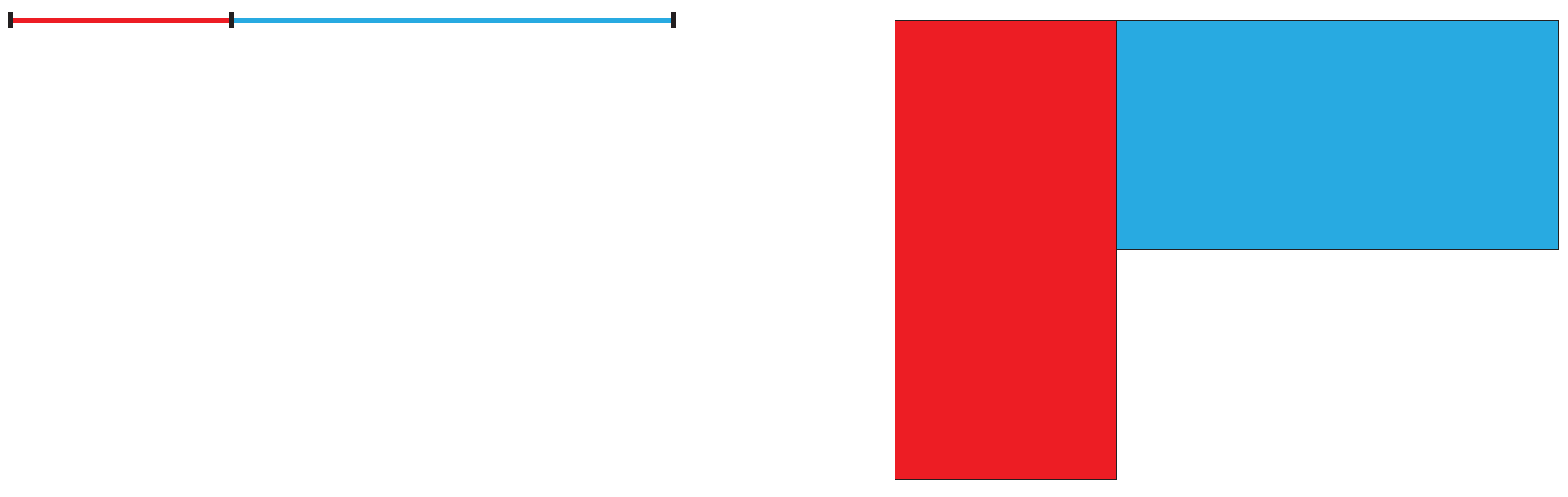}\caption{A Euclidean substitution rule in $\R$ and the associated
hyperbolic tiles in $\HH^2$. In this example, the substitution is on a unit interval
prototile $I$, and the two tiles are the rescaled copies $\alpha I$ and
$(1-\alpha)I$. The heights of the associated hyperbolic tiles correspond
to the scales.}\label{fig:basic patch}
\end{figure}

The Euclidean substitution rule now determines how these hyperbolic tiles are glued together to form a tiling.
Starting from a copy of a prototile positioned on $\mathcal H_1$, we attach below it the hyperbolic tiles corresponding to its substitution patch, and repeat this procedure below each newly exposed horizontal face. This produces an infinite
\emph{tower} extending toward the ideal boundary. Dilating such towers and taking limits in a natural way defines the space
$\X_\sigma^{\hyp}$ of hyperbolic tilings studied in this paper.
\begin{figure}[ht!]
			\includegraphics[scale=0.25]{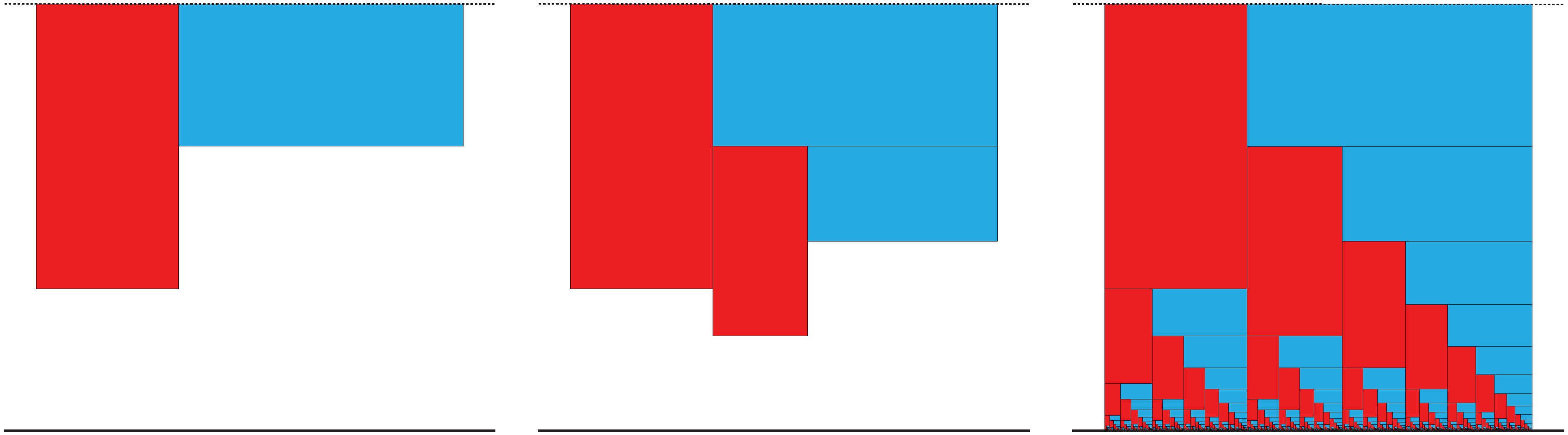}\caption{The gluing process and the infinite tower.}\label{Fig:Kak_stage2}
	\end{figure}

Certain properties of a multiscale substitution rule $\sigma$ are best given in terms of its associated graph $G_\sigma$. The vertices of  $G_\sigma$ correspond to the prototiles, and every copy of $\alpha T_j$ occurring in the substitution patch of $T_i$ defines an edge in $G_\sigma$ from vertex $i$ to vertex $j$, with length $\log(1/\alpha)$. If $G_\sigma$ is
strongly connected, then $\sigma$ is called \emph{irreducible}, and if $G_\sigma$
contains two closed paths of lengths $a,b$ with $a\notin b\Q$, $\sigma$ is \emph{incommensurable}. Otherwise, $\sigma$ is called \emph{commensurable}. Unless otherwise stated, we will assume irreducibility and incommensurability throughout.

The construction comes with two natural actions. For $\yy\in\R^d$ and
$t\in\R$, let
\begin{equation}\label{eq:isometries}
    h_\yy(\xx,s)=(\xx+\yy,s),
    \qquad
    g_t(\xx,s)=(e^t\xx,e^ts).
\end{equation}
These hyperbolic isometries induce on $\X_\sigma^{\hyp}$ the \emph{horospherical} and
\emph{geodesic} actions, respectively, which preserve the family of vertical lines and map vertical prisms to vertical prisms. Moreover, they satisfy
\begin{equation}\label{eq:affine relation}
    g_t h_\yy=h_{e^t\yy}g_t.
\end{equation}

\subsection{Main results}
We establish the connection between the hyperbolic and Euclidean constructions by showing that horizontal sections of hyperbolic tilings give rise to Euclidean multiscale substitution tilings and that a tower can be viewed as a geometric suspension of a Kakutani sequence of partitions. We also study the geometric structure of tilings in $\X_\sigma^\hyp$ and derive asymptotic formulas for their tile statistics.

Our principal dynamical results concern the horospherical and geodesic actions.

\begin{thm}
\label{thm:intro-horospherical}
The horospherical $\R^d$-action on $\X_\sigma^{\hyp}$ is minimal, aperiodic and uniquely ergodic.
\end{thm}

The main ingredient in our proof of unique ergodicity is a uniform frequency theorem for finite legal patches of hyperbolic tiles. The orbit structure of the geodesic action is quite different, and both
dense orbits and periodic orbits can appear. We call a periodic orbit \emph{regular} if the $s$-axis meets no lateral tile boundary. Let $\pi_{\sigma}^{\hyp}(T)$ denote the number of primitive periodic geodesic orbits of period at most $T$, and let $\pi_{\sigma,\reg}^{\hyp}(T)$ count those that are regular. We obtain the following result, which includes a prime orbit theorem for the geodesic action.

\begin{thm}
\label{thm:intro-geodesic}
The geodesic $\R$-action on $\X_\sigma^{\hyp}$ has a dense orbit, and
\begin{equation*}
    \pi_{\sigma,\reg}^{\hyp}(T)
    \sim
    \frac{e^{dT}}{dT}, \quad \text { as } T\rightarrow\infty.
\end{equation*}
If the prototiles are intervals in $\R$, then
\begin{equation*}
    \pi_\sigma^{\hyp}(T)
    \sim
    \frac{e^T}{T}, \quad \text { as } T\rightarrow\infty.
\end{equation*}
\end{thm}

We also record that, with respect to the unique horospherically invariant measure $\mu$, the horospherical action is weakly mixing, while the geodesic action is strongly mixing and satisfies $h_\mu(g_t)=d|t|$. The geodesic action is also topologically mixing.

\subsection*{Background and related constructions}

The present construction grew out of our earlier study of multiscale substitution rules and the sequences of partitions \cite{SmilanskyUD} and Euclidean tilings \cite{SmilanskySolomon} they generate. We refer to these papers and the references therein for a detailed discussion of related earlier constructions and of the relevant literature on Euclidean substitution rules, partition processes and tilings.

Two features of our work on the Euclidean theory pointed toward a hyperbolic connection. First,  Euclidean translations and the substitution semi-flow $(F_t)_{t\geq0}$ satisfy
\begin{equation}\label{eq:Euc relation}
    F_t(\TT+\yy)=F_t(\TT)+e^t\yy
\end{equation}
for all $\yy\in\R^d$ and $t\geq0$,
which is the Euclidean analogue of the relation \eqref{eq:affine relation}, with the horospherical and geodesic actions taking the place of the translation and substitution actions, respectively. 
Second, the weighted graph associated with a multiscale substitution assigns
the length $\log(1/\alpha)$ to a substitution occurrence of scale $\alpha$.
This turns multiplication of scales into addition of path lengths, and the
resulting path-counting problems \cite{KSS} led naturally to methods from
hyperbolic dynamics. In the present construction, the same quantity
$\log(1/\alpha)$ is the hyperbolic height of the corresponding tile. Taken
together, these observations suggested that some underlying hyperbolic
structure was already present in the Euclidean constructions.

For substitutions of intervals, closely related hyperbolic tiling systems appear in Kamae's work on numeration systems associated with weighted substitutions. The weighted-substitution framework is developed in
\cite{KamaeLinear}, while the corresponding hyperbolic tiling systems and
their additive and multiplicative dynamics are studied in
\cite{KamaeNumeration}. Mixing properties are considered further in
\cite{KamaeMixing}, and Kamae also studies zeta functions associated with
the scaling action. 
Our approach, based on Euclidean multiscale substitution rules in arbitrary dimension, was developed independently of Kamae's work. In our proof of unique ergodicity, we work with uniform frequencies of finite patches rather than those of individual tiles. In our study of the geodesic action, we focus on its periodic orbit structure and its relation to the substitution graph. In these respects, the present paper complements and extends Kamae's work.

There are several earlier hierarchical hyperbolic tilings of a different
origin. A closely related binary hierarchy is already depicted in Escher's
1957 woodcut \emph{Regular Division of the Plane VI} \cite{Escher}.
B\"or\"oczky \cite{Boroczky} introduced a binary hierarchical tiling of
hyperbolic space in connection with difficulties in defining packing density in hyperbolic space,
and Dolbilin and Frettl\"oh \cite{DolbilinFrettloh} later studied
B\"or\"oczky's tilings and their symmetry groups in arbitrary dimension.
Penrose \cite[Fig.~19]{Penrose} described a related hyperbolic monotile at the end of his account of aperiodic planar tilings, while Radin
\cite{RadinOrbs} discussed related connections between packing density,
aperiodicity and invariant measures. We discuss the connection between these earlier hierarchical tilings and our construction in Section~\ref{subsec:alpha-kakutani}.

\section{Preliminaries and construction of hyperbolic tilings}
\label{sec:construction}

We begin with the necessary details of the construction of the hyperbolic tilings and tiling spaces described in the introduction. 

\subsection{Multiscale substitution schemes}

A \emph{tile} in $\R^d$ is a labeled compact set $T$, which is the
closure of its interior, has positive Lebesgue measure and boundary of measure zero. The label is regarded as part of the tile, so two tiles
with the same support but different labels are distinct. A finite collection of tiles is a \emph{patch} if their interiors are
pairwise disjoint. For a collection $\mathcal P$ of tiles, we write $\supp(\mathcal P)=\cup_{T\in\mathcal P}T$.

\begin{definition}
    A \emph{multiscale substitution scheme} $\sigma$ in $\R^d$ consists of a finite set
of unit-volume tiles 
\begin{equation*}
    \tau_\sigma=(T_1,\ldots,T_n)
\end{equation*}
referred to as \emph{prototiles}, and a substitution rule that assigns to each prototile $T_i$ a
\emph{substitution patch} $\varrho_\sigma(T_i)$ whose support is $T_i$ and
whose tiles are translated and rescaled copies of the prototiles. More
specifically, if $T\in\varrho_\sigma(T_i)$, then there are
$T_j\in\tau_\sigma$, $\xx\in\R^d$, and $0<\alpha_T<1$ such that
\begin{equation*}
    T=\xx+\alpha_T T_j\subset T_i.
\end{equation*}
We say that a labeled tile in $\R^d$ is of \emph{type} $j$ if it is a
translated and rescaled copy of $T_j$.
\end{definition}

The vertex set of the associated graph $G_\sigma$ is $\mathcal V_\sigma=\{1,\ldots,n\}$,
corresponding to the prototiles, or types. The edge set $\mathcal E_\sigma$
represents the occurrences of tiles in the substitution patches, where if the edge
$\varepsilon\in\mathcal E_\sigma$ represents a tile $T$ of type $j$  in $\varrho_\sigma(T_i)$, then its origin vertex is $i$, its terminal vertex is $j$, and its length is
\begin{equation*}
   \ell(\varepsilon)=\log(1/\alpha_T).
\end{equation*}
The length of a path is the sum of the lengths of its edges. Our standing assumptions of irreducibility and incommensurability are that $G_\sigma$ is
strongly connected and contains two closed paths of incommensurable lengths. For examples and illustrations 
of multiscale substitution schemes and their associated graphs, 
see \cite{SmilanskyUD} and
\cite{SmilanskySolomon}.

\subsection{Hyperbolic tiles and towers}\label{subsec:Hyperbolic tiles and towers}

We now make precise the construction described in the introduction. Fix a multiscale substitution scheme $\sigma$ in $\R^d$. If $T$
is a labled tile of type $j$ and scale $0<\alpha_T<1$ in a substitution patch, we
define the corresponding labeled \emph{hyperbolic tile} in $\HH^{d+1}$ by
\begin{equation}\label{eq:hyperbolic_tile}
    T^{\hyp}=T\times[\alpha_T,1],
\end{equation}
with the same label $j$, see Figure~\ref{fig:basic patch} for an illustration. In what follows we will view labeled tiles as pairs of the form $(A,j)$, with $A\subset\HH^{d+1}$ the support of the tile and $j\in\{1,\ldots,n\}$ its label. When we say that a tile is an isometric copy of another, we mean that with respect to their supports, and that they share the same label.

Pick a prototile $T_i\in\tau_\sigma$ and
position $T_i\times\{1\}$ on the horosphere $\mathcal H_1=\R^d\times\{1\}\subset\HH^{d+1}$. Place the hyperbolic tiles corresponding to the tiles of
$\varrho_\sigma(T_i)$ below it, so that their top faces are in $\mathcal H_1$, where \emph{above}, \emph{below}, \emph{top} and \emph{bottom} are understood with respect to the $s$ coordinate.
These tiles form the patch $\varrho^{\hyp}_\sigma(T_i)$. If $T^{\hyp}=T\times[\alpha_T,1]$
is one of these tiles and is of type $j$, we continue similarly and place below its bottom face
$T\times\{\alpha_T\}$ an isometric copy of $\varrho^{\hyp}_\sigma(T_j)$ so that its top face coincides with $T\times\{\alpha_T\}$.  

Repeating this procedure indefinitely produces the \emph{tower} $\Pi_i$ rooted at $T_i$, see Figure~\ref{Fig:Kak_stage2} for an illustration. It follows from the construction that tiles in $\Pi_i$ are in correspondence with nonempty finite directed paths in $G_\sigma$ starting at $i$. A tile corresponding to a path $p$ has a lower face lying on $\mathcal H_{e^{-\ell(p)}}$, which has hyperbolic distance $\ell(p)$ from  $\mathcal H_1$. In this way $\Pi_i$ has the combinatorics of the rooted tree obtained by unfolding $G_\sigma$ from $i$. 

We note that the tiles in $\Pi_i$ are all isometric copies of the hyperbolic tiles defined by $\sigma$, and have pairwise disjoint interiors, and  $\Pi_i$ tiles the entire vertical prism $T_i\times(0,1]$. If $T^{\hyp}$ is a tile in $\Pi_i$, all tiles in the vertical prism below $T^{\hyp}$ are its \emph{descendants}.

\subsection{The hyperbolic tiling space}

Let $\mathscr L$ denote the space of labeled tiles in $\HH^{d+1}$ with label set $\{1,\ldots,n\}$, equipped with the product of the Hausdorff topology on tile supports and the discrete topology on the label set.
Let $B_R$ denote the hyperbolic ball of radius $R$ centered at $(\mathbf{0},1)$. For $R,\delta>0$, we say that two collections of labeled tiles $\mathcal P_0$ and $\mathcal P_1$ are $\delta$-close on $B_R$ if, for $i=0,1$ and every tile $(Q,j)\in\mathcal P_i$ with $Q\cap B_R\neq\varnothing$, there is a tile $(Q',j)\in\mathcal P_{1-i}$ so that $Q,Q'$ are of Hausdorff distance less than $\delta$. 

To define convergence of collections of labeled tiles, we say that $\mathcal P_k\to\mathcal T$ if, for every $R>0$ and $\delta>0$ we have that $\mathcal P_k$ and $\mathcal T$ are $\delta$-close on $B_R$ for all sufficiently large $k$. Thus, on every fixed bounded region, tile supports converge and their labels eventually agree. This is equivalent to the \emph{Chabauty--Fell topology} obtained by viewing patches and tilings as closed subsets of the space of labeled tiles. The topology on closed sets originates in the work of Chabauty
\cite{Chabauty} and was extended to closed subsets of general locally
compact spaces by Fell \cite{Fell}. For its relation with the local
rubber topology used in aperiodic order, see Lenz and Stollmann
\cite{LenzStollmann}.

Note that the hyperbolic isometries $h_\yy$ and $g_t$ defined in \eqref{eq:isometries}
act on collections of hyperbolic tiles in the natural way,
preserving the labels. In particular, $h_\yy$ moves a tower horizontally,
while $g_t$ delates both its horizontal and vertical coordinates. For $t>0$, we will call $g_t\Pi_i$ an \emph{expanded tower}. To pass from towers to tilings of $\HH^{d+1}$, we consider partial
limits of translations of expanded towers in the Chabauty--Fell topology.

\begin{definition}\label{def:tiling space}
The \emph{hyperbolic tiling space} $\X_\sigma^{\hyp}$ consists of all
tilings of $\HH^{d+1}$ that arise as limits of sequences of collections of labeled tiles of the form
\begin{equation*}
(h_{\yy_k}g_{t_k}\Pi_{i_k})_{k\in\N},
\end{equation*}
with $t_k\to\infty$ as $k\to\infty$. 
\end{definition}

Since the substitution patches contain only finitely many tile
occurrences, every tile in every tower, and hence in every
tiling $\mathcal T\in\X_\sigma^{\hyp}$, is an isometric copy of one of the finitely many hyperbolic tiles defined in \eqref{eq:hyperbolic_tile}. We denote the finite set of isometry classes of the tiles appearing in tilings in $\X_\sigma^{\hyp}$ by $\mathcal A_\sigma$. A nonempty finite patch is \emph{legal} if, up to an isometry $h_\yy g_t$, it is contained in one of the towers $\Pi_i$. Not every patch occurring in a tiling in $\X_\sigma^\hyp$ is necessarily legal, as will be illustrated in Proposition \ref{prop:alpha-flc}.  

\begin{prop}
\label{prop:hyp-space}
The hyperbolic tiling space $\X_\sigma^{\hyp}$ is nonempty and compact.
It is invariant under the horospherical and geodesic actions, and both
actions are continuous.
\end{prop}

This follows from convergence arguments similar to those concerning Euclidean multiscale tiling spaces in \cite[Proposition~4.3 and Corollary~4.4]{SmilanskySolomon}. The following result states that the structure of the towers is preserved under passage to the limit, and follows directly from the definitions. 

\begin{lem}\label{lem:descendant-towers}
Let $\mathcal T\in\X_\sigma^\hyp$, and suppose that a tile
$R\in\mathcal T$ has type $j$ and bottom face
\begin{equation*}
    (\xx+aT_j)\times\{a\}.
\end{equation*}
Then the tiles below this face form the translated and rescaled
tower $h_\xx g_{\log a}\Pi_j$.
\end{lem}

\section{Horizontal sections, Euclidean tilings and Kakutani partitions}
\label{sec:sections}

The hyperbolic construction offers a unified framework for the study of Euclidean objects generated by substitution rules. In this section we will see how tilings in $\X_\sigma^{\hyp}$ may be viewed as liftings of Euclidean multiscale substitution tilings generated by $\sigma$, while towers provide geometric embeddings of Kakutani sequences of partitions, with the vertical direction playing the role of time. In addition, we will discuss some earlier related hyperbolic constructions, and consider the question of finite local complexity.  

\subsection{Euclidean multiscale tilings as horizontal sections}
\label{subsec:euclidean-sections}

Let $\X_\sigma$ denote the Euclidean multiscale tiling space associated
with $\sigma$. Recall from \cite[Definition~2.10]{SmilanskySolomon} that
the substitution semi-flow produces the generating patches
\begin{equation*}
    F_t(T_i),\qquad t\geq0,\quad i=1,\ldots,n,
\end{equation*}
by inflating $T_i$ by $e^t$ and repeatedly substituting every tile whose volume is strictly greater than one, until all remaining tiles have volume at most one. In particular, a tile of unit volume is not yet substituted. By \cite[Proposition~4.3]{SmilanskySolomon}, $\X_\sigma$ may equivalently be
described as the space of tilings of $\R^d$ obtained as limits
of translates of these generating patches. We note that, in contrast with the hyperbolic tilings studied here, an
incommensurable Euclidean multiscale tiling contains tiles at infinitely
many scales, and hence infinitely many isometry classes of tiles.

\begin{definition}\label{def:sections and section tiles}
    The \emph{section} of a tiling $\mathcal T\in\X_\sigma^{\hyp}$ at the horosphere $\mathcal H_s$ is the intersection of the hyperbolic tiles in $\mathcal{T}$ with $\mathcal H_s$, with the convention that if $\mathcal H_s$ coincides with a horizontal boundary between hyperbolic tiles, then the tiles above are retained and those of the patch below are discarded from the intersection. A similar definition under the same tile-choosing convention defines the section of $g_t\Pi_i$ at $\mathcal H_s$, for $t>\log s$. The resulting Euclidean tiles are called \emph{section tiles}.
\end{definition}

\begin{figure}[ht!]
			\includegraphics[scale=0.2]{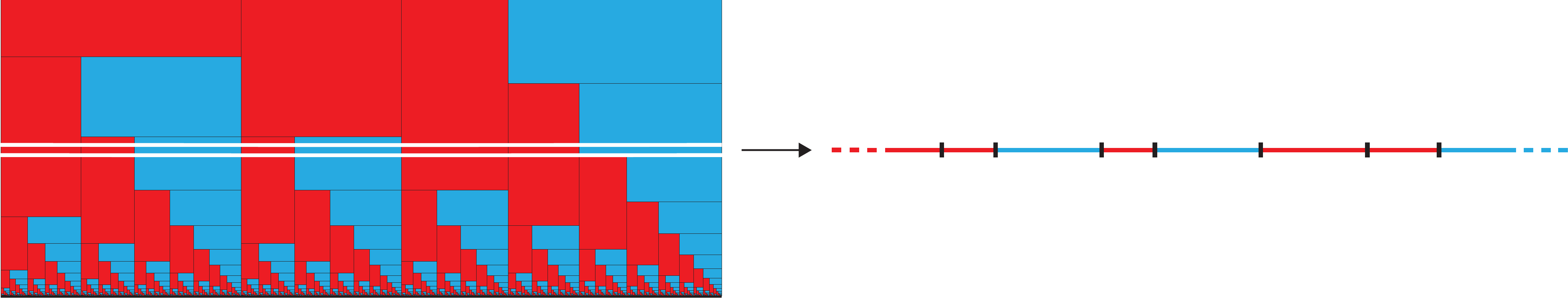}\caption{A Euclidean multiscale substitution tiling as a horizontal section of a hyperbolic tiling.}\label{Fig:projection}
	\end{figure}

Let $\mathcal{M}(\mathcal{T})$ denote the section of $\mathcal T\in\X_\sigma^{\hyp}$ at $\mathcal H_1$. Identifying $\mathcal H_1$ with $\R^d$, this makes $\mathcal{M}(\mathcal{T})$ a Euclidean tiling, see Figure~\ref{Fig:projection} for an illustration.

The convention in Definition \ref{def:sections and section tiles} agrees with that of the substitution semi-flow: tiles of unit volume appear in $F_t(T_i)$ rather than their substitution patches. For a tower, the relation with the generating patches is immediate from
the construction: for every $t>0$, the section of $g_t\Pi_i$ at
$\mathcal H_1$ is precisely $F_t(T_i)$. The restriction $t>0$ is only
needed because the non-substituted prototile $T_i=F_0(T_i)$ corresponds to the root of the tower,
rather than to one of its hyperbolic tiles.

We next verify that the same correspondence holds after passage to a
limit. Let
\begin{equation}\label{eq:approximating towers}
h_{\yy_k}g_{t_k}\Pi_{i_k}\longrightarrow\mathcal T.
\end{equation}
Away from horizontal tile faces, taking the section at
$\mathcal H_1$ commutes with this convergence. If a horizontal face of
$\mathcal T$ lies in $\mathcal H_1$, our convention selects the tile
above it. In this case, we can apply to the approximating towers in \eqref{eq:approximating towers} arbitrarily small negative geodesic displacements tending to zero, and in this way
arrange that the corresponding faces lie just below
$\mathcal H_1$. The limit is unchanged, while the resulting
sections converge to $\mathcal M(\mathcal T)$. These sections are
translates of generating patches, and therefore $\mathcal M(\mathcal T)\in\X_\sigma$
by \cite[Proposition~4.3]{SmilanskySolomon}.

The compatibility of the two constructions gives the following.

\begin{prop}
\label{prop:section relations}
For every $\mathcal T\in\X_\sigma^\hyp$, $\yy\in\R^d$ and $t\geq0$,
\begin{equation*}
    \mathcal M(h_\yy\mathcal T)
      =\mathcal M(\mathcal T)+\yy,
    \qquad
    \mathcal M(g_t\mathcal T)
      =F_t\bigl(\mathcal M(\mathcal T)\bigr).
\end{equation*}
Thus $\mathcal M$ intertwines the horospherical action with Euclidean
translation and the positive geodesic action with the substitution
semi-flow.
\end{prop}

\begin{proof}
The first identity follows directly from the definition of the section.
For the second, moving from $\mathcal H_1$ to
$\mathcal H_{e^{-t}}$ follows the descendants of the tiles
in the section. By Lemma~\ref{lem:descendant-towers}, these descendants
are exactly those specified by the substitution rule. After rescaling
$\mathcal H_{e^{-t}}$ to $\mathcal H_1$ by $g_t$, and recalling our convention for the case $\mathcal H_1$ intersects a horizontal tile face, this is precisely the
substitution semi-flow $F_t$. 
\end{proof}

\begin{remark}
The section map $\mathcal M$ is generally not onto. The Euclidean tiling space $\X_\sigma$ is closed and may thus contain limiting configurations in which a tile of unit volume has `already' been replaced by its substitution patch, configurations which cannot occur in the image of $\mathcal M$.
\end{remark}

\subsection{Kakutani sequences of partitions}\label{subsec:Kakutani_partitions}

Given a substitution rule $\sigma$ and a prototile $T_i$, we set $\pi_0=\{T_i\}$, and define $\pi_{m+1}$ by substituting all tiles of maximal volume in $\pi_m$ according to $\sigma$. Then $(\pi_m)_{m\geq0}$ is the Kakutani sequence of partitions of $T_i$ generated by $\sigma$, see \cite{SmilanskyUD} for further details and background.

\begin{figure}[ht!]
			\includegraphics[scale=0.2]{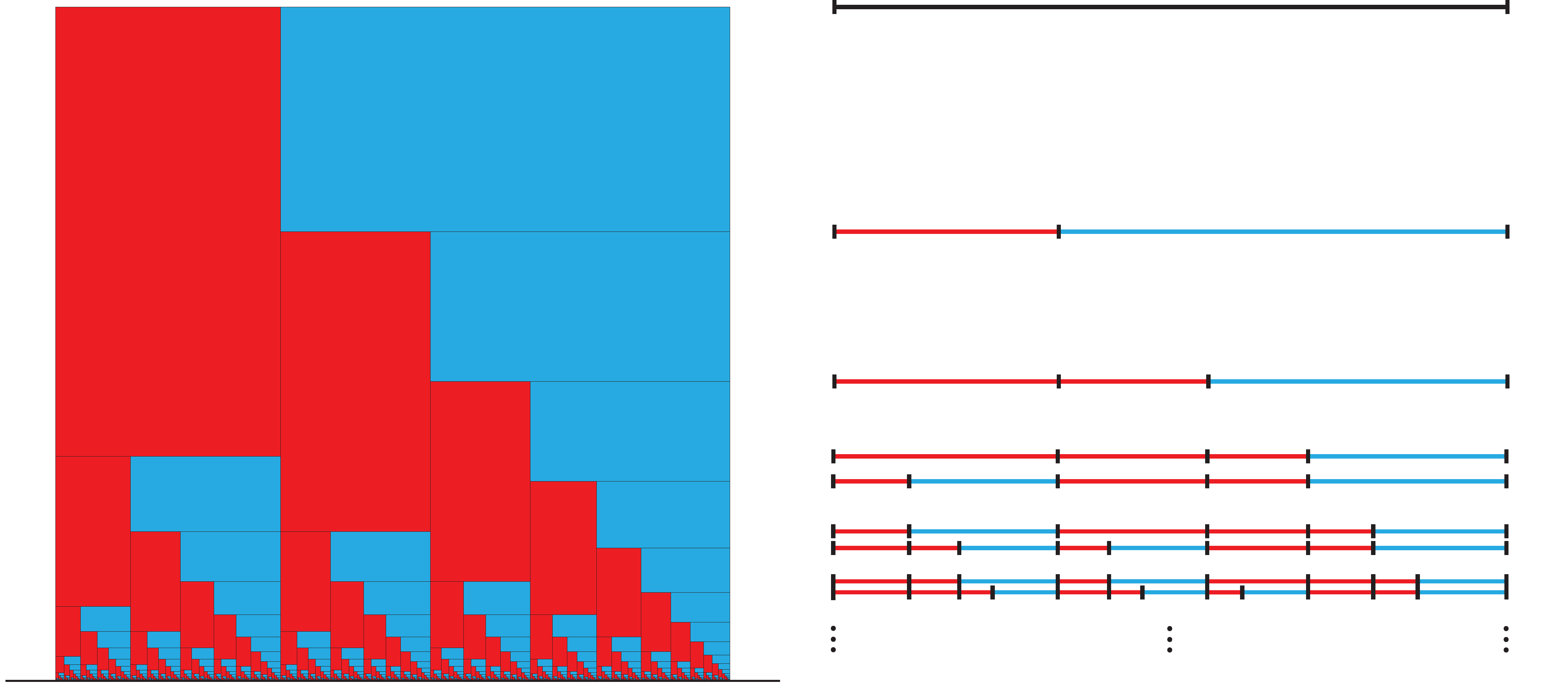}\caption{A Kakutani sequence of partitions embedded in a tower.}\label{Fig:partition}
	\end{figure}

The substitution procedure and the resulting partitions are geometrically realized in the tower $\Pi_i$. Starting from $\mathcal H_1$ and moving down the tower, a horizontal section remains unchanged until the horosphere reaches the bottom face of
one or more tiles. These are precisely the tiles of maximal volume in the current partition, and passing below their bottom faces replaces them by their substitution patches. More precisely, let $t_0=0$, and let $0<t_1<t_2<\cdots$ be the successive values of $t$
for which $\mathcal H_{e^{-t}}$ contains the bottom face of a tile of
$\Pi_i$. The initial partition is $\pi_0=\{T_i\}$, and for every
$m\geq1$, the section at
$\mathcal H_{e^{-t}}$ is a copy of $\pi_m$ whenever $t_{m-1}<t\leq t_m$.
In this way the sequence $(\pi_m)_{m\geq0}$ is naturally embedded in the tower, as illustrated in Figure~\ref{Fig:partition}.

\subsection{The $\alpha$-Kakutani substitution and related hyperbolic constructions}
\label{subsec:alpha-kakutani}

For $0<\alpha<1$, the $\alpha$-Kakutani substitution rule substitutes the unit interval $I$ by two intervals of lengths $\alpha$ and $1-\alpha$, positioned from left to right, in similarity to Kakutani's interval-splitting construction \cite{Kakutani}. We denote the substitution rule by
\begin{equation*}
    I\longmapsto \alpha I\sqcup(1-\alpha)I.
\end{equation*}
The associated graph has a single vertex and two loops of lengths
$\log(1/\alpha)$ and $\log(1/(1-\alpha))$, so the scheme is
incommensurable precisely when the ratio of these numbers is
irrational. For any $\alpha\neq 1/2$, the corresponding tilings of $\HH^{2}$ contain $|\mathcal A_\sigma|=2$ tiles up to isometry. Figures \ref{fig:basic patch} and \ref{Fig:Kak_stage2} illustrate the substitution rule, the hyperbolic tiles and the tower in the incommensurable case $\alpha=1/3$.

In the context of hyperbolic tilings, the same family of substitution rules occurs in Kamae's work, where the one-symbol substitution carries the two weights $p$ and $1-p$, see  \cite[Example~3.5]{KamaeIntroduction}. 
Two commensurable parameter values connect the construction with the earlier hyperbolic examples mentioned in the introduction. For $\alpha=1/2$, the two tile heights are both $\log 2$, giving the binary
hierarchy appearing in Escher's \emph{Regular Division of the Plane VI}
\cite{Escher} and in B\"or\"oczky's tilings \cite{Boroczky}. The binary case is also related to symbolic dynamics on the
Baumslag--Solitar group $BS(1,2)$, as discussed in
\cite{AubrunSchraudner} in the context of substitutive hyperbolic tilings.

\begin{figure}[ht!]
    \includegraphics[scale=0.5]{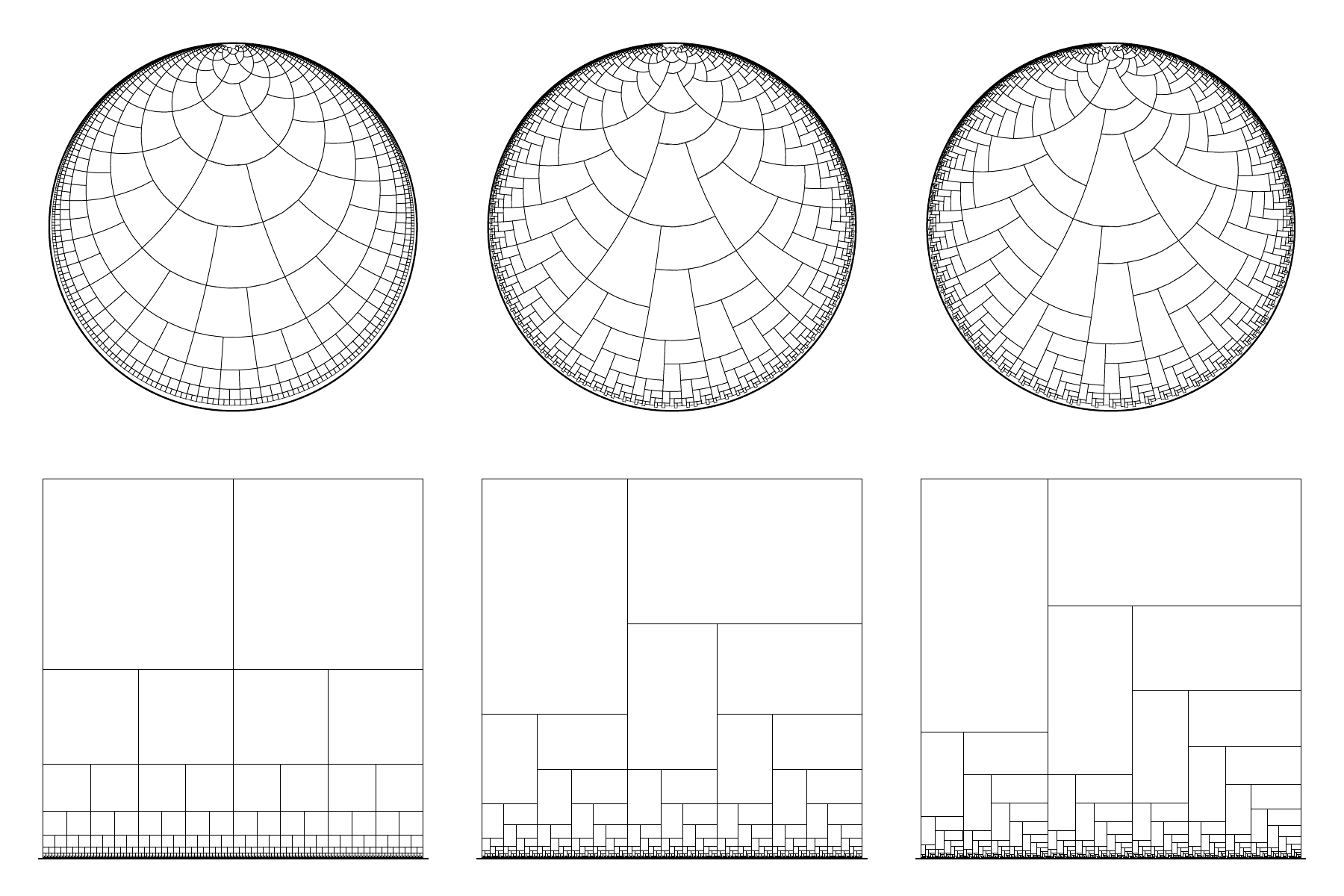}
    \caption{Three members of the $\alpha$-Kakutani family in the disk and
    upper half-space models. From left to right:
    $\alpha=1/2$, $\alpha=\varphi^{-2}$, and $\alpha=1/3$.
    The first two are commensurable, while the third is incommensurable.}
    \label{fig:alpha-comparison}
\end{figure}

In the case $\alpha=\varphi^{-2}$, where $\varphi=\frac{1+\sqrt5}{2}$
is the golden ratio, we have $1-\alpha=\varphi^{-1}$, so the two tile heights are
$2\log\varphi$ and $\log\varphi$. This gives the $2:1$ height relation
suggested by the L-shaped hyperbolic tile in
\cite[Fig.~19]{Penrose}.
Figure~\ref{fig:alpha-comparison} compares these two commensurable examples
with the incommensurable case $\alpha=1/3$, both in the disk model and in
the upper half-space tower picture.

Escher's lizards in his \emph{Regular Division of the Plane VI} suggest another way of viewing the dependence on
$\alpha$: one can ask whether the rectangular tiles in the tower can be
replaced by interlocking shapes for other values of the parameter. For
incommensurable choices, neighboring hierarchies occur in infinitely many
relative positions, which may require rather exotically shaped lizards. 

The following makes the corresponding local complexity statement precise.

\begin{prop}
\label{prop:alpha-flc}
The hyperbolic tiling space associated with the $\alpha$-Kakutani rule has
finite local complexity if and only if the rule is commensurable, that is,
if and only if
\begin{equation*}
    \frac{\log(1/\alpha)}
         {\log(1/(1-\alpha))}
    \in\Q.
\end{equation*}
\end{prop}

Here finite local complexity is understood with respect to the isometries generated by $h_\yy$ and $g_t$: for every $R>0$, only finitely many patches formed by the tiles meeting a hyperbolic ball of radius $R$ occur, up to these hyperbolic isometries.

\begin{proof}
Consider the common vertical boundary between the two tiles of the first substitution patch, as in the left of Figure~\ref{Fig:Kak_stage2}. Along this vertical line, the descendants to the right are all of hyperbolic height $\log(1/\alpha)$, and those to the left are of height $\log(1/(1-\alpha))$. 
In the incommensurable case, the relative vertical positions of adjacent tiles on opposite sides of this boundary take infinitely many values, producing infinitely many noncongruent local configurations, and so the associated tiling space cannot have finite local complexity.

In the commensurable case, there is $\lambda>0$ such that every path
length in $G_\sigma$ is an integer multiple of $\lambda$. Then all
horizontal tile faces in a tower lie in $\lambda\Z$ in
logarithmic height, or in a translated copy of $\lambda\Z$ after applying an isometry of the form $h_\yy g_t$ to the tower, and so a hyperbolic ball of fixed radius can meet
only finitely many such levels. Since there are only finitely many basic tile shapes and each substitution patch contains only finitely many tiles, only
finitely many patches of any fixed radius can occur, up to the isometries $h_\yy g_t$. The same is true in the limit, finishing the proof.
\end{proof}

The classification in Proposition~\ref{prop:alpha-flc} is special to the $\alpha$-Kakutani family, and in general incommensurability does not imply infinite local complexity by itself. For example,
consider the rule
\begin{equation*}
    I\longmapsto
    \frac15 I\sqcup\frac35 I\sqcup\frac15 I.
\end{equation*}
It is incommensurable, since its associated graph contains loops of
lengths $\log 5$ and $\log(5/3)$, whose ratio is irrational.
Nevertheless, its hyperbolic tiling space has finite local complexity.
Indeed, the descendants along a common vertical boundary are obtained by repeatedly taking the rightmost tile on one side and the leftmost tile on the other, all of which have hyperbolic height $\log 5$. Since there are only finitely many pairs of neighboring tiles in the substitution patch, adjacent tiles on opposite sides of such boundaries can occur in only finitely many relative vertical positions. Thus only finitely many local configurations of any fixed radius occur.

\section{Supertiles and tile statistics}
\label{sec:statistics}

Supertile decompositions are a standard tool in the study of Euclidean
substitution tilings. There, supertiles are finite patches supported on
inflated prototiles and are used to study both statistical properties of
tilings and the structure of the tiling space. The $t$-supertiles introduced below play the analogous role for the hyperbolic construction.

\begin{figure}[ht]
    \centering
    \includegraphics[width=.4\textwidth]{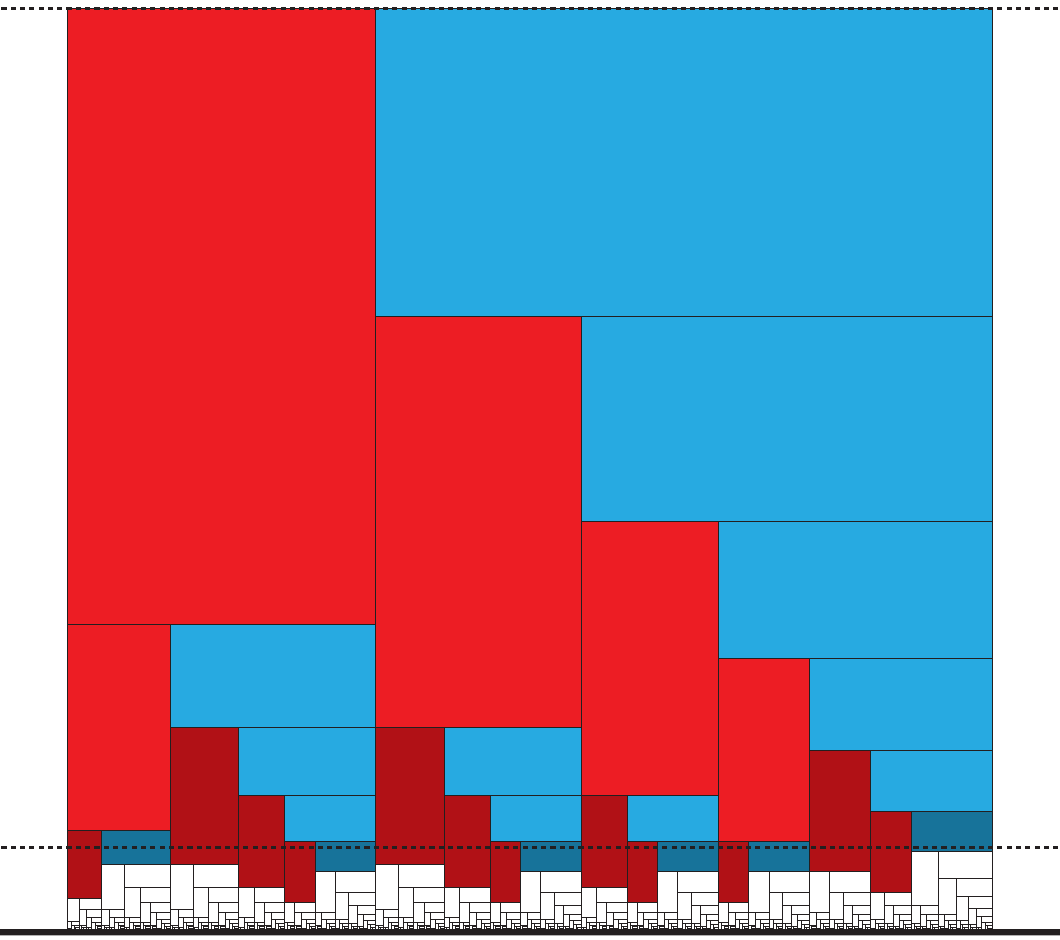}
    \caption{A $t$-supertile $\Pi_i(t)$. The lower dotted
line is the horosphere $\mathcal H_{e^{-t}}$, and the shaded tiles meeting it are the frontier tiles.}
    \label{fig:t-supertile}
\end{figure}

\begin{definition}
    Let $i\in\{1,\ldots,n\}$ and $t>0$. The \emph{$t$-supertile of type $i$} is
\begin{equation*}
    \Pi_i(t)
    =
    \left\{
        R\in\Pi_i:
        \operatorname{int}(R)\cap\mathcal H_s\neq\varnothing
\text{ for some }s>e^{-t}    \right\},
\end{equation*}
the patch of tiles of $\Pi_i$ with top horizontal face strictly above the
horosphere $\mathcal H_{e^{-t}}$. Tiles that meet
$\mathcal H_{e^{-t}}$ are its \emph{frontier tiles}, and the remaining tiles lie entirely strictly above this horosphere, see Figure~\ref{fig:t-supertile}.
\end{definition}

\subsection{Tile counting in supertiles}\label{subsec:counting}

We now obtain asymptotic tile-counting formulas for the supertiles $\Pi_i(t)$. We use the substitution, volume and entropy matrices associated
with $\sigma$, following the notation of
\cite[Section~2.2]{SmilanskyStatistics}. Their entries are
\begin{equation*}\label{eq:S_V_H_matrices}
    (S_\sigma)_{ij}
    =
    \sum_{\substack{T\in\varrho_\sigma(T_i)\\
                    T\text{ of type }j}}
    1,
    \quad
    (V_\sigma)_{ij}
    =
    \sum_{\substack{T\in\varrho_\sigma(T_i)\\
                    T\text{ of type }j}}
    \vol T,\quad (H_\sigma)_{ij}
    =
    \sum_{\substack{T\in\varrho_\sigma(T_i)\\
                    T\text{ of type }j}}
    -\vol T\log(\vol T).
\end{equation*}
The matrices $S_\sigma$, $V_\sigma$ and $H_\sigma$ record the
combinatorial, volume and entropy data of the substitution rule, respectively. Let $\mathbf v$ be the positive left Perron--Frobenius eigenvector of
$V_\sigma$ normalized so that $\mathbf v^T\mathbf 1=1$. Since the prototiles have unit volume and
$\varrho_\sigma(T_i)$ is a partition of $T_i$, we have
\begin{equation*}
    \mathbf v^TV_\sigma=\mathbf v^T,
    \qquad V_\sigma\mathbf 1=\mathbf 1.
\end{equation*}

\begin{thm}
\label{thm:supertile-counts}
Consider the tiles of type $r$ in
the $t$-supertile $\Pi_i(t)$. Then
\begin{align*}
    &\#\{\text{type-$r$ frontier tiles in }\Pi_i(t)\}
    =
    \frac{[\mathbf v^T(S_\sigma-V_\sigma)]_r}
         {\mathbf v^TH_\sigma\mathbf 1}
    e^{dt}+o(e^{dt})\\
    &\#\{\text{type-$r$ tiles in }\Pi_i(t) \text{ strictly above }\mathcal H_{e^{-t}}\}
    =
    \frac{v_r}{\mathbf v^TH_\sigma\mathbf 1}
    e^{dt}+o(e^{dt}),
\end{align*}
uniformly over the initial types $i$.
In particular, the total number of tiles satisfies
\begin{equation*}
    \#\Pi_i(t)
    =
    \frac{\mathbf v^TS_\sigma\mathbf 1}
         {\mathbf v^TH_\sigma\mathbf 1}
    e^{dt}+o(e^{dt}), \quad \text { as } t\rightarrow\infty.
\end{equation*}
\end{thm}
\begin{proof}
The correspondence between tiles in towers and paths in the associated graph implies that frontier
tiles correspond to walks in $G_\sigma$ of length exactly $t$, while tiles lying strictly above
$\mathcal H_{e^{-t}}$ correspond to paths from vertex $i$ of
length strictly less than $t$. Note that we distinguish between \emph{paths}, which begin and end at vertices, and \emph{walks}, which may terminate at interior points of edges.
 
For a frontier tile of type $r$, the terminal edge of the corresponding
walk has terminal vertex $r$, and so
\cite[Theorem~2.3]{SmilanskyStatistics} provides the first formula. Type-$r$ tiles that lie strictly above
$\mathcal H_{e^{-t}}$ correspond to paths terminating at vertex $r$. The result then follows from the path-counting result
\cite[Theorem~1(i)]{KSS}, combined with the computation of the constants in 
\cite[Lemma~3.2]{SmilanskyStatistics} while accounting for our choice of
edge lengths $\ell(\varepsilon)=\log(1/\alpha_T)$.
We note that although \cite[Theorem~1(i)]{KSS} is stated for paths of length at most
$t$, paths of length exactly $t$ are negligible. Indeed, they correspond to
walks terminating at vertices, and
\cite[Theorem~3.1]{SmilanskyStatistics} implies that the proportion of these tends to zero.
Combining both contributions, using
$\mathbf v^TV_\sigma=\mathbf v^T$ and summing over $r$ gives the total number of tiles in a $t$-supertile. 
\end{proof}

\begin{remark}
The counting results of Theorem~\ref{thm:supertile-counts} can be refined to
count individual substitution occurrences, for example, the number of red tiles and blue tiles in the $t$-supertile illustrated in Figure \ref{fig:t-supertile}, which are both of the same type but are not isometric copies of each other. In the graph language, this
amounts to distinguishing between different edges with the same terminal vertex, rather than summing over all of them. Even more generally, one may prescribe the position at which the path terminates within its final edge, see
\cite[Theorem~3.1]{SmilanskyStatistics}. We will use this refinement later in the proof of uniform patch frequencies.
\end{remark}

We will also need the following consequence of the uniform distribution of
the horizontal sections.

\begin{lem}\label{lem:boundary-tiles}
For every $i$,
\begin{equation*}
    \#\bigl\{
        R\in\Pi_i(t):
        R\cap(\partial T_i\times(0,1])\neq\varnothing
    \bigr\}
    =
    o(e^{dt})
\end{equation*}
as $t\to\infty$.
\end{lem}

\begin{proof}
First, we fix $u>0$ and consider the horizontal section of $\Pi_i$ at the horosphere $\mathcal H_{e^{-u}}$. By the discussion in Section~\ref{subsec:Kakutani_partitions}, this is one of the partitions in the Kakutani
sequence of $T_i$ generated by the substitution rule. By
\cite[Theorem~1.9 and Remark~1.10]{SmilanskyUD}, these partitions become
uniformly distributed as $u\to\infty$, and the Euclidean diameters of the tiles in the
sections tend uniformly to zero. Since $\vol(\partial T_i)=0$, we deduce that the proportion of tiles in the section that meet
$\partial T_i$ tends to zero. Indeed, for any neighborhood $U$ of
$\partial T_i$, all such tiles are eventually contained in $U$, while
$\vol(U)$ can be made arbitrarily small. By Theorem \ref{thm:supertile-counts}, the total number of tiles in the section is
$O(e^{du})$, and so the number of tiles that meet $\partial T_i$ is $o(e^{du})$.

Let $\alpha<1$ be the largest scale of tiles appearing in the substitution patches $\varrho_\sigma(T_i)$, and let $0<\eta<\log(1/\alpha)$. Then $\eta$ is less than the least hyperbolic
height among the tiles in $\Pi_i(t)$, and so each tile in $\Pi_i(t)$ either meets the horosphere
$\mathcal H_{e^{-t}}$ or some horospheres of the form $\mathcal H_{e^{-k\eta}}$ for $k=0,1,\ldots$. Moreover, each tile meets at most a uniformly bounded number of such horospheres. 

Let $\varepsilon>0$. As shown above, for all 
sufficiently large $k\in \N$ the number of tiles that intersect both $\partial T_i$ and the horosphere $\mathcal H_{e^{-k\eta}}$ is $O(\varepsilon e^{k\eta d})$, while the finitely many remaining sections contribute $O(1)$. Since 
\begin{equation*}
    \sum_{k=0}^{\lfloor{t/\eta}\rfloor}\varepsilon e^{k\eta d}= O(\varepsilon e^{dt}),
\end{equation*}
and since $\varepsilon$ is arbitrary, the total number of boundary tiles in $\Pi_i(t)$ is 
 $o(e^{dt})$.
\end{proof}

\subsection{A hyperbolic interpretation of the Euclidean statistics}
\label{subsec:hyperbolic stats}
The Euclidean tile statistics obtained in
\cite{SmilanskyUD, SmilanskyStatistics} include two natural limiting distributions of
tile types in a Kakutani sequence of partitions $(\pi_m)_{m\geq 0}$: the proportion of tiles of each type by number, and the
proportion of Euclidean volume occupied by each type. More precisely,
\begin{equation}\label{eq:frequencies}
    \begin{aligned}
    &\frac{\#\{\text{tiles of type }r \text{ in }\pi_m\}}
         {\#\{\text{all tiles in }\pi_m\}} \xrightarrow{\qquad} \frac{[\mathbf v^T(S_\sigma-V_\sigma)]_r}
         {\mathbf v^T(S_\sigma-V_\sigma)\mathbf 1},
         \\    &\vol\bigl(\bigcup\{\text{tiles of type }r\text{ in }\pi_m\}\bigr)         \xrightarrow{\qquad}  \frac{[\mathbf v^T H_\sigma]_r}
         {\mathbf v^T H_\sigma\mathbf 1}.  
         \end{aligned}
\end{equation}

Both admit a simple interpretation in terms of the associated hyperbolic tiles. Consider the two measures on $\HH^{d+1}$ given by
\begin{equation*}
    d\nu_0(\xx,s)=\frac{d\xx\,ds}{s^{d+1}}
    \quad\text{and}\quad
    d\nu_1(\xx,s)=\frac{d\xx\,ds}{s}.
\end{equation*}
Note that $\nu_0$ is hyperbolic volume, and taking logarithmic height $t=\log(1/s)$, we have
$s=e^{-t}$ and $|ds/dt|=s$, and so $d\nu_1=d\mathbf x\,dt$ in the coordinates
$(\mathbf x,t)$. It follows that $\nu_1$ is the product of the $d$-dimensional Euclidean volume on horizontal sections and hyperbolic arclength along the vertical direction. 

\begin{prop}\label{prop:frequencies as measures}
    For $k=0,1$, let
\begin{equation*}
    m_k(r)
    =
    \sum_{i=1}^n v_i
    \sum_{\substack{T\in\varrho_\sigma(T_i)\\
                    T\text{ of type }r}}
    \nu_k(T^{\hyp}).
\end{equation*}
Then 
\begin{equation*}
    \begin{aligned}
    &\frac{\#\{\text{tiles of type }r \text{ in }\pi_m\}}
         {\#\{\text{all tiles in }\pi_m\}} \xrightarrow{\qquad} \frac{m_0(r)}{\sum_q m_0(q)},
         \\    &\vol\bigl(\bigcup\{\text{tiles of type }r\text{ in }\pi_m\}\bigr)         \xrightarrow{\qquad}  \frac{m_1(r)}{\sum_q m_1(q)}.  
         \end{aligned}
\end{equation*}
\end{prop}

\begin{proof}
Let $T\in\varrho_\sigma(T_i)$ be a tile of scale $\alpha_T$, and let
$T^{\hyp}=T\times[\alpha_T,1]$ be its associated hyperbolic tile. Since
$\vol T=\alpha_T^d$, direct integration gives
\begin{equation}\label{eq:hyperbolic tile measures}
    \nu_0(T^{\hyp})
    =
    \frac{1-\vol T}{d}
    \quad\text{and}\quad
    \nu_1(T^{\hyp})
    =
    \frac{\vol T\log(1/\vol T)}{d}.
\end{equation}
Consequently
\begin{equation*}
    d
    \sum_{\substack{T\in\varrho_\sigma(T_i)\\
                    T\text{ of type }r}}
    \nu_0(T^{\hyp})
    =
    (S_\sigma-V_\sigma)_{ir}
    \quad\text{and}\quad
    d
    \sum_{\substack{T\in\varrho_\sigma(T_i)\\
                    T\text{ of type }r}}
    \nu_1(T^{\hyp})
    =
    (H_\sigma)_{ir}.
\end{equation*}
Combining this with \eqref{eq:frequencies} and the definition of $m_0(r),m_1(r)$ completes the proof. 
\end{proof}

In other words, the frequencies in \eqref{eq:frequencies} can be computed by normalizing the weighted $\nu_0$ and $\nu_1$ measures of the associated hyperbolic tiles. For example, the two basic hyperbolic tiles in the $\alpha$-Kakutani rule have $\nu_0$-measures $1-\alpha$ and $\alpha$, and $\nu_1$-measures
$\alpha\log(1/\alpha)$ and
$(1-\alpha)\log(1/(1-\alpha))$, respectively. Normalizing with respect to the appropriate measure of the entire hyperbolic substitution patch recovers the distributions established in \cite[Example~8.4]{SmilanskyUD}.

\section{Horospherical dynamics}
\label{sec:horospherical}

We now study the horospherical $\R^d$-action on
$\X_\sigma^\hyp$. By
Proposition~\ref{prop:section relations}, horizontal sections intertwine this action with the translation action on the Euclidean
multiscale tiling space. In this way, the horospherical dynamics can be viewed as a natural hyperbolic lifting of
the Euclidean translation dynamics.

\subsection{Minimality and aperiodicity}
\label{subsec:hor-minimality}
We begin with the first two assertions of Theorem~\ref{thm:intro-horospherical}. 

\begin{thm}\label{thm:hor-minimality}
The horospherical action on $\X_\sigma^\hyp$ is minimal.
\end{thm}

\begin{proof}
Let $\mathcal T,\mathcal S\in\X_\sigma^\hyp$. We show that the horospherical orbit of $\mathcal T$ comes arbitrarily close to $\mathcal S$. Fix $R, \delta>0$, and denote by $L$ the maximal hyperbolic height of all tiles that appear in tilings in $\X_\sigma^\hyp$, which exists since all tiles in such tilings are isometric copies of a finite set of hyperbolic tiles. Fixing $m>R+L$, the centered hyperbolic ball $B_R$ lies strictly below the bottom faces of all tiles meeting $\mathcal H_{e^m}$ in tilings in $\X_\sigma^\hyp$.

Put $\mathcal T^{\rm{Euc}}=\mathcal M(g_{-m}\mathcal T)$ and $\mathcal S^{\rm{Euc}}=\mathcal M(g_{-m}\mathcal S)$, then $\mathcal T^{\rm{Euc}}, \mathcal S^{\rm{Euc}}\in \X_\sigma$. Recall that the Euclidean tiling space $\X_\sigma$ is minimal with respect to the translation action
\cite[Theorem~6.1]{SmilanskySolomon}. Then there is a sequence
$(\zz_k)_{k\in \N}$ in $\R^d$ such that
\begin{equation}\label{eq:Euc convergence}
\mathcal T^{\rm{Euc}}+\zz_k\longrightarrow\mathcal S^{\rm{Euc}}.
\end{equation}
Let $U=\xx+aT_j$ be a tile in $\mathcal S^{\rm{Euc}}$, and let $Q$ be the hyperbolic tile in $g_{-m}\mathcal S$ which gives rise to $U$. Then the bottom face of $Q$ is $(\xx+aT_j)\times\{a\}$, and by Lemma~\ref{lem:descendant-towers} the tiles below this face form $h_\xx g_{\log a}\Pi_j$.
Only a finite number of Euclidean tiles of $\mathcal S^{\rm{Euc}}$ are required to determine $g_{-m}\SS$ on $g_{-m}B_R$, and by \eqref{eq:Euc convergence}, for each such tile $U=\xx+aT_j$ and all sufficiently large $k$, there is a corresponding tile $U_k=\xx_k+a_kT_j$ of $\mathcal T^{\rm{Euc}}+\zz_k$, with $\xx_k\to\xx$ and $a_k\to a$. Let $Q_k$ be the corresponding hyperbolic tile of $h_{\zz_k}g_{-m}\mathcal T$ meeting $\mathcal H_1$. Its bottom face is $(\xx_k+a_kT_j)\times\{a_k\}$, and as before, the tiles below it form $h_{\xx_k}g_{\log a_k}\Pi_j$.
As $\xx_k\to\xx$ and $a_k\to a$, the corresponding tiles meeting $g_{-m}B_R$ converge, preserving labels, to the tiles of $h_\xx g_{\log a}\Pi_j$ meeting $g_{-m}B_R$. Hence, for all sufficiently large $k$, $h_{\zz_k}g_{-m}\mathcal T$ and $g_{-m}\mathcal S$ are $\delta$-close on $g_{-m}B_R$.

Finally, recall that $h_{\zz_k}g_{-m}=g_{-m}h_{e^m\zz_k}$. Applying the isometry $g_m$, which sends $g_{-m}B_R$ to $B_R$ and preserves hyperbolic Hausdorff distance, shows that $h_{e^m\zz_k}\mathcal T$ and $\mathcal S$ are $\delta$-close on $B_R$ for all sufficiently large $k$. Since $R$ and $\delta$ were arbitrary, every horospherical orbit is dense.
\end{proof}

For a fixed nonzero $\yy\in\R^d$, the interior of any tile appearing sufficiently high in a tiling in $\X_\sigma^\hyp$ must overlap with its translate by $h_\yy$. This simple observation proves the following.

\begin{prop}\label{prop:hor-aperiodic}
The horospherical action on $\X_\sigma^\hyp$ is aperiodic.
\end{prop}

Indeed, we prove a stronger statement: aperiodicity already holds at the level of the collection of hyperbolic tiles meeting any fixed horosphere.

\begin{prop}
\label{prop:section aperiodicity}
For every $\mathcal T\in\X_\sigma^\hyp$ and every $r>0$, the collection of hyperbolic tiles of $\mathcal T$ meeting $\mathcal H_r$ has no nonzero horizontal period.
\end{prop}

\begin{proof}
Since $g_{-\log r}\mathcal T\in\X_\sigma^\hyp$, it is enough to consider $r=1$. Suppose that the collection of hyperbolic tiles of $\mathcal T$ meeting $\mathcal H_1$ has horizontal period $\yy$. Then the Euclidean section $\mathcal S=\mathcal M(\mathcal T)\in\X_\sigma$
has the same period, and so $\mathcal S+\yy=\mathcal S$. 
It follows from \eqref{eq:Euc relation} that for every $t>0$ the tiling $F_t(\mathcal S)$ has period $e^t\yy$. Since the Euclidean translation action on $\X_\sigma$ is minimal, see \cite[Theorem~6.1]{SmilanskySolomon}, $\mathcal S$ itself must also have period $e^t\yy$, and therefore also period $(e^t-1)\yy$, for every $t>0$. If $\yy\neq0$, we get nonzero periods tending to zero as $t\to0$, which is impossible for a tiling by bounded tiles with disjoint interiors. Hence $\yy=0$.
\end{proof}

In particular, we establish the following Euclidean consequence.

\begin{cor}\label{cor}
Every tiling in $\X_\sigma$ is aperiodic.
\end{cor}

\subsection{Uniform patch frequencies}

We establish the existence of an appropriate form of uniform frequencies for finite legal patches. These frequencies will later be used to determine the values of invariant measures on a generating family of cylinder sets in order to prove unique ergodicity.

Recall that $\mathcal A_\sigma$ denotes the finite set of isometry classes of labeled hyperbolic tiles appearing in tilings in $\X_\sigma^\hyp$.
For each element of $\mathcal A_\sigma$, choose a control point in the relative interior
of its upper face, and let every copy under an isometry $h_\yy g_t$ inherit
the corresponding point. For every $\mathcal T\in\X_\sigma^\hyp$, the resulting set of control points is uniformly discrete in the hyperbolic metric, with a separation constant independent of $\mathcal T$. 

To define a control point for a finite legal patch $\mathcal P$, choose one tile as a reference tile and normalize $\mathcal P$ so that its control point is $(\mathbf{0},1)$. The reference point of an occurrence of the form $h_\yy g_{-u}\mathcal P$ in a tiling $\mathcal T\in\X_\sigma^\hyp$ is $(\yy,e^{-u})$, and so $u$ is its logarithmic height. Given $\mathcal T\in\X_\sigma^\hyp$, a bounded measurable set $A\subset\R^d$ and a bounded interval $I\subset\R$, set
\begin{equation}\label{eq:patch_counting}
N_{\mathcal P,I}(A,\mathcal T)
=
\#\bigl\{(\yy,u)\in A\times I:h_\yy g_{-u}\mathcal P\subset\mathcal T\bigr\}.
\end{equation}
We note that the interval $I$ is the hyperbolic counterpart to the \emph{interval of scales} in the Euclidean multiscale setting \cite[Section~9]{SmilanskySolomon}. 
A direct consequence of uniform discreteness is that for every bounded interval $I$ there are constants $C,R>0$ such that
\begin{equation}\label{eq:local-occurrence bound}
N_{\mathcal P,I}(A,\mathcal T)\leq C\,\vol(A^{+R})
\end{equation}
for every bounded measurable $A$ and every $\mathcal T\in\X_\sigma^\hyp$, where $A^{+R}$ denotes the $R$-neighborhood of $A$ in $\R^d$. We extend the definition in \eqref{eq:patch_counting} to expanded towers of the form $g_t\Pi_i$, and note that the inequality in \eqref{eq:local-occurrence bound} holds for expanded towers.

To state the next result, recall that a sequence $(A_q)_{q\geq1}$ of bounded measurable subsets of $\R^d$ is a \emph{van Hove sequence} if $\vol(A_q)\to\infty$ and if for every $R>0$
$$
\frac{\vol((\partial A_q)^{+R})}{\vol(A_q)}\longrightarrow0, \quad \text { as } q\rightarrow\infty.
$$
For $m>0$ and $\mathcal T\in\X_\sigma^\hyp$,
consider the section of $\mathcal T$ at $\mathcal H_{e^m}$ as in Definition \ref{def:sections and section tiles}. Identify $\mathcal H_{e^m}$ with $\R^d$ and let $D_m(\mathcal T)\subset\R^d$ denote the union of boundaries of the Euclidean section tiles in this section.

\begin{lem}\label{lem:large tower boundaries}
 For every $R>0$ and every van Hove sequence $(A_q)_{q\geq1}$,
\begin{equation}\label{eq:large tower lemma}
    \lim_{m\to\infty}\limsup_{q\to\infty}
\sup_{\substack{\mathcal T\in\X_\sigma^\hyp\\ \yy\in\R^d}}
\frac{\vol\bigl((A_q+\yy)\cap D_m(\mathcal T)^{+R}\bigr)}{\vol(A_q)}
=0.
\end{equation}
Moreover, for every horospherically invariant Borel probability measure $\mu$ on $\X_\sigma^\hyp$,
$$
\mu\bigl\{\mathcal T\in\X_\sigma^\hyp:\dist(\mathbf{0},D_m(\mathcal T))<R\bigr\}\longrightarrow0,\qquad\text{as }m\to\infty.
$$
\end{lem}

\begin{proof}
Let $\alpha_*>0$ be the minimal scale appearing in the substitution rule $\sigma$. A Euclidean section tile in the section of $\mathcal T$ at $\mathcal H_{e^m}$ is of the form $U=\xx+e^m\beta T_j$, with $\alpha_*<\beta\leq1$. For fixed $R>0$, we set
$$
\varepsilon_m(R)=
\max_j\sup_{\alpha_*<\beta\leq1}
\frac{\vol\bigl((\partial(e^m\beta T_j))^{+R}\bigr)}{\vol(e^m\beta T_j)}.
$$
Then $\vol\bigl((\partial U)^{+R}\bigr)\leq \varepsilon_m(R)\vol(U)$.
The prototiles $T_j$ are of unit volume, and so 
$$
\varepsilon_m(R)
=
\max_j\sup_{\alpha_*<\beta\leq1}
\vol\bigl((\partial T_j)^{+R/(e^{m}\beta)}\bigr)
\leq
\max_j\vol\bigl((\partial T_j)^{+R/(e^{m}\alpha_*)}\bigr).
$$
Since $\vol(\partial T_j)=0$ we deduce that $\varepsilon_m(R)\to0$ as $m\to\infty$.

Let $U$ range over section tiles with $(\partial U)^{+R}\cap A\neq\varnothing$. Since $\diam(U)\leq De^m$, where $D=\max_j\diam(T_j)$, the union of all such tiles is contained in $A^{+(R+De^m)}$. Therefore
$$
\vol\bigl(A\cap D_m(\mathcal T)^{+R}\bigr)
\leq
\sum_U\vol\bigl(U\cap(\partial U)^{+R}\bigr)
\leq
\varepsilon_m(R)\sum_U\vol(U)
\leq
\varepsilon_m(R)\vol\bigl(A^{+(R+De^m)}\bigr),
$$
where the last inequality uses the disjointness of tile interiors. Taking  $A=A_q+\yy$ and dividing by $\vol(A_q)$, this gives
$$\frac{\vol\bigl((A_q+\yy)\cap D_m(\mathcal T)^{+R}\bigr)}{\vol(A_q)}\leq \varepsilon_m(R)
\frac{\vol\bigl((A_q+\yy)^{+(R+De^m)}\bigr)}{\vol(A_q)},
$$
and so by the van Hove property we see that
$$\limsup_{q\to\infty}\frac{\vol\bigl((A_q+\yy)\cap D_m(\mathcal T)^{+R}\bigr)}{\vol(A_q)}\leq \varepsilon_m(R),
$$
uniformly in $\yy$ and $\mathcal T$. Letting $m\to\infty$ we deduce the first assertion \eqref{eq:large tower lemma}.

For the second assertion, denote
$E_m(R)=\{\mathcal T\in\X_\sigma^\hyp:\dist(\mathbf{0},D_m(\mathcal T))<R\}$.
By our convention for horizontal sections, a hyperbolic tile $T\times[a,b]$ contributes to the section at height $e^m$ if and only if $a\leq e^m<b$. Then $E_m(R)$ is the countable union, over $n\in\Z_{\geq 1}$ and $r\in\Q\cap(0,R)$, of the sets of tilings containing a tile $T\times[a,b]$ satisfying
\begin{equation}\label{eq:tower bound ineq}
    a\leq e^m,\qquad
b\geq e^m+\frac1n,\qquad
\dist(\mathbf{0},\partial T)\leq r.
\end{equation}
These sets are closed under local convergence, since the specified tiles meet the compact set $\overline{B_r(\mathbf{0})}\times\{e^m\}$ and the three inequalities \eqref{eq:tower bound ineq} are preserved in the limit. We deduce therefore that $E_m(R)$ is Borel.

Averaging over $\xx\in A_q$ and using the fact that $h_{-\xx}\mathcal T\in E_m(R)$ is equivalent to $\xx\in D_m(\mathcal T)^{+R}$, horizontal invariance of $\mu$ and Fubini imply that
$$
\mu(E_m(R))
=
\frac{1}{\vol(A_q)}
\int_{\X_\sigma^\hyp}
\vol\bigl(A_q\cap D_m(\mathcal T)^{+R}\bigr)\,d\mu(\mathcal T).
$$
As before, by letting $q\to\infty$ we see that
$\mu(E_m(R))\leq\varepsilon_m(R)$, and taking $m\to\infty$ finishes the proof.
\end{proof}

\begin{thm}\label{thm:uniform patch frequencies}
Let $\mathcal P$ be a nonempty finite legal patch and let $I=[a,b)\subset\R$, with $a<b$. There is a constant $\freq(\mathcal P,I)>0$ such that, for every van Hove sequence $(A_q)$,
$$
\sup_{\substack{\mathcal T\in\X_\sigma^\hyp\\ \yy\in\R^d}}
\left|
\frac{N_{\mathcal P,I}(A_q+\yy,\mathcal T)}{\vol(A_q)}
-\freq(\mathcal P,I)
\right|
\longrightarrow0,\quad\text{ as } q\to\infty.
$$
\end{thm}

Our proof shares the general strategy of the supertile argument of Lee, Moody and Solomyak \cite[Appendix~A.1]{LeeMoodySolomyak} and its multiscale adaptation in \cite[Section~9]{SmilanskySolomon}. In the present setting, we decompose expanded towers using high horizontal sections. The refined graph-counting results used in Section~\ref{sec:statistics} determine the contributions from individual towers, while the preceding boundary estimate of Lemma \ref{lem:large tower boundaries} controls occurrences crossing between them.

\begin{proof}
We begin by showing that the normalized number of occurrences of
$\mathcal P$ in expanded
towers converges to a common limit. For $L>0$, we write
$$
n_i(L)=N_{\mathcal P,I}(e^LT_i,g_L\Pi_i).
$$
Choose $m>0$ sufficiently large so that every occurrence of the patch being counted lies entirely below the bottom faces of the hyperbolic tiles that meet $\mathcal H_{e^m}$. This is possible because $\mathcal P$ and $I$ are fixed, while these bottom faces have heights at least $\alpha_*e^m$, where as before, $\alpha_*$ denotes the minimal scale appearing in the substitution rule. We also take $m$ large enough so that $m+\log\alpha_*>0$.

Let $L>m$ and consider the section of $g_L\Pi_i$ at $\mathcal H_{e^m}$. If  $U=\xx+e^m\beta T_j$ with $\alpha_*<\beta\leq1$ is a section tile, then the corresponding hyperbolic tile has bottom face $U\times\{e^m\beta\}$, and the tiles below this face form $h_\xx g_{m+\log\beta}\Pi_j$. The number of occurrences of $\mathcal{P}$ contained in this tower and having reference height in $I$ is precisely $n_j(m+\log\beta)$.

For fixed $m$ and $j$, the function $\beta\mapsto n_j(m+\log\beta)$ for $\beta\in(\alpha_*,1]$ is a bounded step function with finitely many discontinuities. Indeed, as $\beta$ varies, the tower $g_{m+\log\beta}\Pi_j$ and its top boundary $e^m\beta T_j$ are rescaled together. This means that occurrences of $\mathcal{P}$ are preserved under this common rescaling, but their logarithmic heights are shifted. Since $I$ is fixed and $\beta\in(\alpha_*,1]$, only finitely many occurrences can contribute, and each of these contributes only within an interval of values of $\beta$.

The refined path-counting results of \cite[Theorem~3.1 and Lemma~3.2]{SmilanskyStatistics} provide an asymptotic distribution of the types and scales of the Euclidean section tiles in the section of $g_L\Pi_i$ at $\mathcal H_{e^m}$. Applying these with graph-time $L-M$ to the finitely many intervals on which the above counting functions are constant, we get 
\begin{equation}\label{eq:section-count-limit}
e^{-dL}\sum_U n_{j_U}(m+\log\beta_U)\longrightarrow c_m, \quad\text{ as } L\to\infty,
\end{equation}
where the sum ranges over the finitely many section tiles in the section of $g_L\Pi_i$ at $\mathcal H_{e^m}$, with $\beta_U$ and $j_U$ denoting the scale and type of each such tile $U$.
The constant $c_m$ is independent of the initial type $i$, and the inclusion or exclusion of the finitely many interval endpoints does not affect the limit.

The limiting density in \eqref{eq:section-count-limit} concerns the occurrences of $\mathcal P$ inside the individual towers determined by the section tiles, but to find the total number of occurrences  $n_i(L)$, we must estimate the number of those that cross between these towers. These must have their reference points within a fixed horizontal distance $R$ from the boundaries of the section tiles. Indeed, the horizontal extent of an occurrence of $\mathcal P$ relative to its reference point is bounded in terms of $\mathcal P$ and $I$. If that reference point is sufficiently far from the union of all such boundaries, denoted by $D_m(g_L\Pi_i)$, then the entire occurrence must lie below a single tile in the section and therefore belong to its associated tower. 

The section tiles form a partition of $e^LT_i$, which has volume $e^{dL}$, and so the estimate in the proof of Lemma~\ref{lem:large tower boundaries} gives
$$
\vol\bigl(D_m(g_L\Pi_i)^{+R}\bigr)\leq\varepsilon_m(R)e^{dL}.
$$
Combined with \eqref{eq:local-occurrence bound} and enlarging $R$ by a fixed amount if necessary, this implies
\begin{equation*}
0\leq n_i(L)-\sum_U n_{j_U}(m+\log\beta_U)\leq C\varepsilon_m(R)e^{dL},
\end{equation*}
with $C$ independent of $i,L$ and $m$. Together with \eqref{eq:section-count-limit}, we conclude that 
$$
\limsup_{L\to\infty}\max_i\left|e^{-dL}n_i(L)-c_m\right|\leq\delta_m
$$
for some $\delta_m\to0$. Comparing this estimate for two values of $m$ gives $|c_m-c_{m'}|\leq\delta_m+\delta_{m'}$. Therefore $c_m$ converges to a limit, which we denote by $c_{\mathcal P,I}$, and 
\begin{equation}\label{eq:tower frequency lim}
e^{-dL}n_i(L)\longrightarrow c_{\mathcal P,I}, \quad\text{ as } L\to\infty,
\end{equation}
uniformly over the finitely many initial types.

To show that $c_{\mathcal P,I}$ is positive, fix an occurrence of $\mathcal P$ in some tower $\Pi_j$, and let $u_0$ be the logarithmic height of its reference point. Choose a nondegenerate interval $J=[a,b)\subset I$ whose length is smaller than the minimal edge length in $G_\sigma$. Every path from $i$ to $j$ of length in $L-u_0+ J$ determines a copy of $\Pi_j$ in $g_L\Pi_i$ in which the chosen occurrence has reference height in $J$. 

Fix an edge with initial vertex $j$. Each of these paths uniquely extends to a walk of length $L-u_0+b$, terminating in the initial segment of length $b-a$ of this edge. Conversely, every walk of this
length ending in that segment determines such a path, since
$b-a$ is smaller than the edge length. By  \cite[Theorem~3.1]{SmilanskyStatistics} there are $ce^{dL}+o(e^{dL})$ such paths for $c>0$. None is a proper extension of another since their lengths differ by less than
the minimal edge length, and so their corresponding towers have disjoint interiors. It follows that the resulting
occurrences are distinct and so $c_{\mathcal P,I}>0$.

To finish the proof, we extend \eqref{eq:tower frequency lim} to arbitrary tilings and arbitrary van Hove sets. Fix $m$ large and consider the section of an arbitrary tiling $\mathcal T\in\X_\sigma^\hyp$ at $\mathcal H_{e^m}$. For each section tile $U=\xx+e^m\beta T_j$, the corresponding tower contains $n_j(m+\log\beta)$ occurrences. It follows from \eqref{eq:tower frequency lim} that
$$
\frac{n_j(m+\log\beta)}{\vol(U)}
=
e^{-d(m+\log\beta)}n_j(m+\log\beta)
\longrightarrow c_{\mathcal P,I}, \quad\text{ as }m\to\infty,
$$
uniformly in $j$ and $\beta\in[\alpha_*,1]$.

We now set $A=A_q+\mathbf y$ and sum over the section tiles contained in $A$. Since these tiles have diameter at most $De^m$, where $D$ is the maximal diameter of a prototile, those that intersect $A$ but are not contained in it lie in a $De^m$-neighborhood of its boundary $\partial A$. By \eqref{eq:local-occurrence bound} and the van Hove property, their contribution is negligible as $q\to\infty$ for fixed $m$. The remaining omitted occurrences cross boundaries between the towers, and their contribution is uniformly negligible as $m\to\infty$, after taking the van Hove limit, by \eqref{eq:local-occurrence bound} and Lemma~\ref{lem:large tower boundaries}. Hence
$$
\frac{N_{\mathcal P,I}(A_q+\mathbf y,\mathcal T)}
{\vol(A_q)}
\longrightarrow c_{\mathcal P,I},
$$
uniformly in $\mathcal T$ and $\mathbf y$, as required.
\end{proof}

\subsection{Unique ergodicity}

We now use the uniform patch frequencies established above to determine horospherically invariant measures on $\X_\sigma^\hyp$. Our averaging argument follows the approach of Kamae for weighted substitutions \cite{KamaeNumeration}, which considers cylinder sets associated with individual tiles. The single-tile cylinders used below generate the Borel $\sigma$-algebra but are not closed under finite intersections, and so we use Theorem~\ref{thm:uniform patch frequencies} to determine the measures of their finite intersections as well.

Fix $\eta>0$ such that distinct control points in any tiling are at hyperbolic distance at least $2\eta$, which is possible since the control points are uniformly discrete in the hyperbolic
metric.
We first compute the measure of a cylinder corresponding to one legal
finite configuration. Let $B\subset\R^d$ be a bounded half-open box and let
$I\subset\R$ be a bounded half-open interval such that 
$$
\{(\yy,e^{-u}):\yy\in B,\ u\in I\}
$$
has hyperbolic diameter less than $\eta$. For a normalized finite legal
patch $\mathcal P$, define
$$
C(\mathcal P,B,I)=\{\mathcal T\in\X_\sigma^\hyp:h_\yy g_{-u}\mathcal P\subset\mathcal T\text{ for some }(\yy,u)\in B\times I\}.
$$
We note that if
$\mathcal T_k\to\mathcal T$ and $(\yy_k,u_k)\to(\yy,u)$, with
$h_{\yy_k}g_{-u_k}\mathcal P\subset\mathcal T_k$ for every $k$, then
$h_\yy g_{-u}\mathcal P\subset\mathcal T$. Hence, if
$K\subset\R^d\times\R$ is compact, the set of tilings containing
$h_\yy g_{-u}\mathcal P$ for some $(\yy,u)\in K$ is closed. Since the
half-open box $B\times I$ is a countable union of compact sets, the cylinder
$C(\mathcal P,B,I)$ is Borel.

\begin{lem}\label{lem:cylinder measure}
For every horospherically invariant probability measure $\mu$ on $\X_\sigma^\hyp$,
\begin{equation}\label{eq:cylinder measure}
    \mu(C(\mathcal P,B,I))
    =
    \vol(B)\freq(\mathcal P,I).
\end{equation}
\end{lem}

\begin{proof}
Fix a van Hove sequence $(A_q)_{q\geq1}$ in $\R^d$. For every $q\in \N$, averaging over horizontal translations and applying Fubini, the horospheric invariance of $\mu$ gives

\begin{equation*}
\begin{split}
    \mu(C(\mathcal P,B,I))
    &=\frac{1}{\vol(A_q)}\int_{A_q}
\int_{\Xhy}
\mathbf 1_{C(\mathcal P,B,I)}(h_{-\mathbf y}\mathcal T)
\,d\mu(\mathcal T)\,d\mathbf y\\
&=
    \int_{\X_\sigma^\hyp}
    \frac1{\vol(A_q)}
    \int_{A_q}
       \mathbf1_{C(\mathcal P,B,I)}
       (h_{-\yy}\mathcal T)
       \,d\yy\,d\mu(\mathcal T).
\end{split}
\end{equation*}
For fixed $\mathcal T$, an occurrence of $\mathcal{P}$ that has reference point $(\xx,e^u)$ with $u\in I$ is moved into the cylinder window by precisely those translations $h_{-\yy}$ for which $\yy\in\xx-B$. Its contribution to the inner integral is therefore $\vol(A_q\cap(\xx-B))$, which equals $\vol(B)$ whenever $\xx$ lies in $A_q$ sufficiently far from its boundary, and equals zero when $\xx$ lies outside $A_q$ sufficiently far from its boundary. The contributions of distinct occurrences are disjoint, since otherwise two distinct control points would lie in a set of hyperbolic diameter less than $\eta$.

It follows that for some fixed $r>0$ that depends only on $B$,
\begin{equation}\label{eq:cylinder measure bound}
  \left|
\int_{A_q}\mathbf1_{C(\mathcal P,B,I)}(h_{-\yy}\mathcal T)\,d\yy
-\vol(B)N_{\mathcal P,I}(A_q,\mathcal T)
\right|
\leq
\vol(B)N_{\mathcal P,I}((\partial A_q)^{+r},\mathcal T).  
\end{equation}

By \eqref{eq:local-occurrence bound} and the van Hove property, the right-hand side of \eqref{eq:cylinder measure bound} is $o(\vol(A_q))$, uniformly in $\mathcal T$. Dividing by $\vol(A_q)$ gives
$$
\frac1{\vol(A_q)}
\int_{A_q}\mathbf1_{C(\mathcal P,B,I)}(h_{-\yy}\mathcal T)\,d\yy
=
\vol(B)\frac{N_{\mathcal P,I}(A_q,\mathcal T)}{\vol(A_q)}+o(1),
$$
uniformly in $\mathcal T$, and so \eqref{eq:cylinder measure} follows from Theorem~\ref{thm:uniform patch frequencies}.
\end{proof}

Next, we obtain uniqueness of the invariant measure. Choose a countable basis
$\mathscr U$ of relatively compact, open sets in $\HH^{d+1}$, each of
hyperbolic diameter less than $\eta$, where as before $\eta$ is a separation constant between control points. For $a\in\mathcal A_\sigma$ and
$U\in\mathscr U$, let
$$
Z(a,U)
=
\bigl\{
\mathcal T\in\X_\sigma^\hyp:
\text{a tile of class $a$ has its control point in $U$}
\bigr\}.
$$
Note that each set $U$ can contain at most one control point. Since each tile is uniquely and continuously determined by its class and the position of its control point, the positions and classes of the control points determine the local topology of the tiling space. It follows that the sets $Z(a,U)$ generate the Borel $\sigma$-algebra of $\X_\sigma^\hyp$.

We now extend Lemma \ref{lem:cylinder measure} to finite intersections of these one-tile cylinders, which may involve configurations that are not legal patches.

\begin{lem}\label{lem:finite-intersections}
All horospherically invariant probability measures on
$\X_\sigma^\hyp$ have the same value on every finite intersection of
the sets $Z(a,U)$.
\end{lem}

\begin{proof}
Fix $k\geq1$, tile classes $a_1,\ldots,a_k\in\mathcal A$, and sets $U_1,\ldots,U_k\in\mathscr U$. Set
$$
E=\bigcap_{j=1}^k Z(a_j,U_j),
$$
then each $\mathcal T\in E$ has a finite configuration of tiles determined by these conditions. We distinguish between configurations that are legal and those that are not, and show that the latter have measure zero.

Every legal configuration arising in this way is obtained by selecting finitely many tiles from one of the countable towers. It follows that after normalizing with respect to the first selected tile, there are only countably many distinct configurations.
Fix one such configuration, say $\mathcal P$, and let $(\zz_j,s_j)$ for $j=1,\ldots,k$ denote the control
points of its selected tiles, with $(\zz_1,s_1)=(\mathbf0,1)$.
The parameters $(\yy,u)$ for which an occurrence of $\mathcal P$
gives the prescribed selection satisfy
\begin{equation*}
(\yy+e^{-u}\zz_j,e^{-u}s_j)\in U_j,
\qquad\text{for every }j.
\end{equation*}
These conditions define a relatively compact open subset of $\R^d\times\R$, which we
partition into countably many disjoint half-open product boxes
$B_n\times I_n$. Since $(\zz_1,s_1)=(\mathbf 0,1)$, the reference points $(\yy,e^{-u})$ corresponding to these boxes lie in $U_1$, whose hyperbolic diameter is less than $\eta$. The cylinders $C(\mathcal P,B_n,I_n)$ are therefore pairwise disjoint, since $U_1$ contains at most one control point of any tiling. Their union is precisely the subset of $E$ corresponding to this configuration, and Lemma~\ref{lem:cylinder measure} implies that its measure is independent of the choice of horospherically invariant probability measure. Distinct legal configurations correspond to disjoint subsets of $E$, and by countable additivity the measure of the entire legal part of $E$ is therefore independent of the choice of horospherically invariant probability measure.

Let $E_0$ be the remainder, consisting of tilings for which the selected configuration is not legal. This is a Borel set, since it is obtained from $E$ by removing a countable union of the Borel cylinders considered above.
Since the sets $U_j$ are relatively compact and $\AA_\sigma$ is finite, we can choose a compact connected set $K\subset\HH^{d+1}$, independent of $\mathcal T$, containing every tile that can be selected in this way. 

For all sufficiently large $m$, the set $K$ lies strictly below the bottom faces of the hyperbolic tiles meeting $\mathcal H_{e^m}$, in every tiling. If its horizontal projection avoids $D_m(\mathcal T)$, then by connectedness,it lies inside a single Euclidean section tile. All the selected hyperbolic tiles therefore belong to the tower below the corresponding bottom face, and Lemma~\ref{lem:descendant-towers} makes their configuration legal. 

Consequently, for all sufficiently large $m$,
$$
E_0\subset\bigl\{\mathcal T\in \X_\sigma^\hyp:\dist({\bf0},D_m(\mathcal T))<R\bigr\}, 
$$
with $R>0$ chosen so that the horizontal projection of $K$ is contained in the open Euclidean ball of radius $R$ about the origin.
By Lemma~\ref{lem:large tower boundaries}, $\mu(E_0)=0$ for every invariant probability measure $\mu$. Since the measure of $E\setminus E_0$ is independent of $\mu$, and $\mu(E_0)=0$, it follows that $\mu(E)$ is independent of $\mu$, as required.
\end{proof}

\begin{proof}[Proof of Theorem \ref{thm:intro-horospherical}]
Minimality and aperiodicity were proved in
Theorem~\ref{thm:hor-minimality} and Proposition~\ref{prop:hor-aperiodic}, respectively. To prove unique
ergodicity, fix $\mathcal T\in\X_\sigma^\hyp$ and a van Hove sequence $(A_q)_{q\geq 1}$, and
consider the following probability measures 
\begin{equation*}
    \mu_q
    =
    \frac1{\vol(A_q)}
    \int_{A_q}\delta_{h_\yy\mathcal T}\,d\yy,
\end{equation*}
where $\delta_{\mathcal S}$ denotes the Dirac measure at
$\mathcal S$. Since $\X_\sigma^\hyp$ is compact, the sequence $(\mu_q)_{q\geq 1}$ has a weak-* accumulation point. Note that for every fixed $\zz\in\R^d$, the symmetric difference
$(A_q+\zz)\triangle A_q$ is contained in the $\|\zz\|$-neighborhood of
$\partial A_q$, and so has volume $o(\vol(A_q))$ by the van Hove
property. Then for any continuous function $f$ on $\X_\sigma^\hyp$
$$
\left|\int f\circ h_\zz\,d\mu_q-\int f\,d\mu_q\right|
\leq \|f\|_\infty
\frac{\vol((A_q+\zz)\triangle A_q)}{\vol(A_q)}
\longrightarrow 0.
$$
It follows that every weak-* accumulation point of $(\mu_q)_{q\geq 1}$ is horospherically invariant.

Let $\mu,\mu'$ be two horospherically invariant Borel probability measures. By
Lemma~\ref{lem:finite-intersections}, they agree on every finite
intersection of the one-tile cylinders $Z(a,U)$. Recall that a $\pi$-system is a nonempty collection of sets closed under finite intersections. The finite intersections of the sets $Z(a,U)$, together with $\X_\sigma^\hyp$, form a $\pi$-system generating the Borel $\sigma$-algebra. Since $\mu$ and $\mu'$ agree on this family, it follows from the uniqueness consequence of Dynkin's $\pi$--$\lambda$ theorem \cite[Theorems~A.1.4--A.1.5]{Durrett} that $\mu=\mu'$.
\end{proof}

Let $\mu$ denote the unique horospherically invariant probability
measure on $\X_\sigma^\hyp$.

\begin{cor}\label{cor:mu geodesic-invariant}
The measure $\mu$ has full support and is invariant under the geodesic
action.
\end{cor}

\begin{proof}
The support of $\mu$ is a nonempty closed horospherically invariant
subset of $\X_\sigma^\hyp$, and so minimality implies it is the entire space. By \eqref{eq:affine relation} we have 
$g_t h_\yy g_{-t}=h_{e^t\yy}$, and so $(g_t)_*\mu$ is horospherically invariant for every $t$. By unique
ergodicity we deduce that
$(g_t)_*\mu=\mu$
for every $t\in\R$, finishing the proof.
\end{proof}

We say that the horospherical $\R^d$-action is \emph{weakly mixing
with respect to $\mu$} if it has no non-constant eigenfunctions in
$L^2(\X_\sigma^\hyp,\mu)$. Here an eigenfunction is a nonzero $f\in L^2(\X_\sigma^\hyp,\mu)$ for
which there is a \emph{frequency} $\boldsymbol\xi\in\R^d$ such that
\begin{equation}\label{eq:eigengunction}
    f(h_\yy\mathcal T)=e^{2\pi i\langle\boldsymbol\xi,\yy\rangle}f(\mathcal T)
\end{equation}
for every $\yy\in\R^d$ and almost every $\mathcal T$. The following result follows from the relation \eqref{eq:affine relation} between the two actions by a standard spectral argument.

\begin{prop}\label{prop:horospherical-weak-mixing}
The horospherical $\R^d$-action is weakly mixing with respect to $\mu$.
\end{prop}

\begin{proof}
Let $f\neq0$ be an eigenfunction of the horospherical action with frequency $\boldsymbol\xi\in\R^d$. By \eqref{eq:affine relation}, for every $t\in\R$ we have
$$
(f\circ g_t)(h_\yy\mathcal T)=e^{2\pi i\langle e^t\boldsymbol\xi,\yy\rangle} (f\circ g_t)(\mathcal T)
$$
for every $\yy\in\R^d$ and almost every $\mathcal T$. Since $\mu$ is invariant under the geodesic action, $\|f\circ g_t\|_2=\|f\|_2>0$, and so $f\circ g_t$ is a nonzero eigenfunction with frequency $e^t\boldsymbol\xi$.

If $\boldsymbol\xi\neq\mathbf{0}$, varying $t$ yields uncountably many eigenfunctions with distinct frequencies. Since eigenfunctions with distinct frequencies are orthogonal, this contradicts the separability of $L^2(\X_\sigma^\hyp,\mu)$. Hence $\boldsymbol\xi=\mathbf{0}$, and by ergodicity of the horospherical action, $f$ is constant almost everywhere. Thus the action is weakly mixing.
\end{proof}

We say that the horospherical action is \emph{strongly mixing with respect
to $\mu$} if
$$
\mu(A\cap h_{-\yy}B)\longrightarrow\mu(A)\mu(B)
\qquad\text{as }\|\yy\|\to\infty
$$
for all Borel sets $A,B\subseteq\X_\sigma^\hyp$.
For the one-dimensional incommensurable systems considered by Kamae, the
action corresponding to our horospherical action has pure Lebesgue spectrum,
see \cite[Theorem~3.7]{KamaeIntroduction}. In particular, it is strongly
mixing. This stronger conclusion does not generally extend to higher-dimensional substitutions, as demonstrated by the following example.

\begin{example}\label{ex:horo not s.m.}
Consider the incommensurable substitution rule in $\R^2$ illustrated in Figure~\ref{fig:mixingrule},  obtained by dividing the unit square into three strips parallel to the $x_2$-axis, of widths $1/2$, $1/3$ and $1/6$ that contain $2$, $3$ and $6$ squares, respectively. 
\begin{figure}[ht]
    \centering
    \includegraphics[width=.5\textwidth]{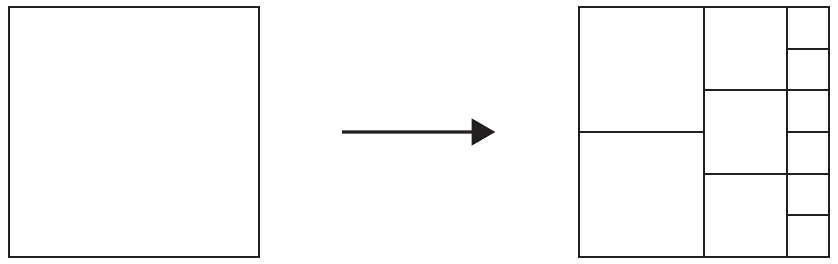}
    \caption{A substitution rule in $\R^2$ on a single square prototile.}
    \label{fig:mixingrule}
\end{figure}

Let $\X_\sigma^\hyp$ be the space of tilings of $\HH^3$ it generates. 
Since the squares in each $x_2$-strip are identically substituted, in every tower and hence in every tiling in $\X_\sigma^\hyp$, all hyperbolic tiles whose interiors meet a given line parallel to the $x_2$-axis have the same hyperbolic height.
 Let $A\subset\X_\sigma^\hyp$ be the set of tilings for which
$(\mathbf 0,1)$ lies in the interior of a tile of hyperbolic
height $\log 2$. Then $0<\mu(A)<1$, and $h_{(0,y)}A=A$ for every $y\in\R$, up to a null set. It follows that
$$
\mu\bigl(A\cap h_{(0,-y)}A\bigr)=\mu(A)
$$
for every $y$, which does not converge to $\mu(A)^2$. The
horospherical action is therefore not strongly mixing and, in particular, does not have pure Lebesgue spectrum.
\end{example}

\section{Geodesic dynamics}
\label{sec:geodesic}

We now turn to the geodesic $\R$-action on $\X_\sigma^\hyp$ and the proof of Theorem~\ref{thm:intro-geodesic}. As described in Proposition~\ref{prop:section relations}, taking sections at $\mathcal{H}_1$ intertwines the positive geodesic action with the Euclidean multiscale substitution semi-flow. In this way, the geodesic action provides a realization of the substitution dynamics in the hyperbolic setting.

\subsection{Geodesic addresses and dense orbits}

Recall from Section~\ref{subsec:Hyperbolic tiles and towers} that the tiles in a tower are indexed by finite paths in $G_\sigma$. We will use this correspondence to construct dense orbits in $\X_\sigma^\hyp$ and to describe regular periodic orbits. Throughout this section, we use the terms \emph{path} and \emph{closed} when referring to the graph $G_\sigma$ and reserve \emph{orbit} and \emph{periodic} for the geodesic action.

A tiling is \emph{axis-regular} if the $s$-axis meets no lateral tile boundary (those parallel to the $s$-axis). For an axis-regular tiling, the successive tiles met by the $s$-axis determine a bi-infinite path $(\varepsilon_k)_{k\in\Z}$ in $G_\sigma$, which we call its \emph{vertical address}. We index the edges in the order in which the tiles are met as $s$ decreases, with $\varepsilon_0$ corresponding to the tile containing $(\mathbf{0},1)\in\HH^{d+1}$, choosing the tile above if $(\mathbf{0},1)$ lies on a horizontal face. The \emph{phase} of an axis-regular tiling is the hyperbolic distance along the $s$-axis between the upper face of the tile corresponding to $\varepsilon_0$ and the point $(\mathbf{0},1)$, and belongs to $(0,\ell(\varepsilon_0)]$.

Let $\varepsilon\in \mathcal{E}_\sigma$ be an edge in $G_\sigma$ from vertex $i$ to vertex $j$, and assume that $\xx_\varepsilon+\alpha_\varepsilon T_j$ is the corresponding tile in the substitution patch $\varrho_\sigma(T_i)$. Define the Euclidean \emph{placement map} on $\R^d$ by
$$
\phi_\varepsilon(\xx)=\xx_\varepsilon+\alpha_\varepsilon\xx,
$$
and extend it to a path $\gamma=\varepsilon_1\cdots \varepsilon_k$ by setting $\phi_\gamma=\phi_{\varepsilon_1}\circ\cdots\circ\phi_{\varepsilon_k}$.

\begin{lem}\label{lem:interior-return}
For every type $i$ there is a closed path $\gamma$ in $G_\sigma$, based at $i$, such that
\begin{equation*}
\phi_\gamma(T_i)\subset\interior(T_i).
\end{equation*}
\end{lem}

\begin{proof}
Since all substitution scales are smaller than one, the maximal tile diameter tends to zero under successive substitutions. Consequently, after finitely many substitutions of $T_i$, we obtain a tile contained entirely in $\interior(T_i)$. By irreducibility, this tile has a descendant of type $i$, giving the required closed path.
\end{proof}

We refer to the projection of a set in $\HH^{d+1}$ onto $\R^d$ as its \emph{horizontal projection}.

\begin{lem}\label{lem:finite address}
Let $\mathcal T\in\X_\sigma^\hyp$ be axis-regular, and suppose that the horizontal projections of its tiles that meet the $s$-axis exhaust $\R^d$. Then for every compact $K\subset\HH^{d+1}$, the restriction of $\mathcal T$ to $K$ can be determined arbitrarily well by a sufficiently long finite segment of its vertical address and its phase.
\end{lem}

\begin{proof}
By assumption, $K$ lies in the interior of the tower below some ancestor tile meeting the $s$-axis. The negative entries of the address up to this tile, together with the phase, determine its
type and vertical position. The positive entries specify successive descendant tiles that meet
the $s$-axis and their positions relative to the ancestor tile. Since the diameters of their horizontal projections tend
to zero, the horizontal position of the tower can be determined to arbitrary precision.
\end{proof}

Not every bi-infinite path in $G_\sigma$ can be realized as the vertical address of an axis-regular tiling. For example, in the $\alpha$-Kakutani case of Section~\ref{subsec:alpha-kakutani}, a path obtained by repeatedly following either of the two loops gives
rise to a tiling of only half of $\HH^2$. The following proposition gives a sufficient condition for such a realization in terms of \emph{interior-return loops}, namely the closed paths with the property described in Lemma~\ref{lem:interior-return}.

\begin{prop}
\label{prop:address realization}
Let $(\varepsilon_k)_{k\in\Z}$ be a bi-infinite path in $G_\sigma$.
Suppose that there is an interior-return loop $\gamma$ that occurs
arbitrarily far along each of its two tails. Then there is an axis-regular
tiling $\mathcal T\in\X_\sigma^\hyp$ having
$(\varepsilon_k)_{k\in\Z}$ as its vertical address.
\end{prop}

\begin{proof}
First, we position a tile corresponding to $\varepsilon_0$, so that its interior
meets $\mathcal H_1$. We then construct the ancestor and descendant tiles as specified
by the bi-infinite path. Their horizontal projections are nested and shrink to a point in the positive direction, which we translate to coincide with the $s$-axis. The interior-return loops in the negative direction ensure that the ancestor tiles have projections containing arbitrarily large neighborhoods of the origin, while those in the positive direction ensure that it lies in the interior of every projection. It follows that the sequence of nested towers defined by these tiles exhausts $\HH^{d+1}$, and their union is the required axis-regular tiling.
\end{proof}

We can now establish the first part of Theorem~\ref{thm:intro-geodesic}.

\begin{thm}\label{thm:dense-geodesic}
The geodesic action on $\X_\sigma^\hyp$ has a dense orbit.
\end{thm}

\begin{proof}
Enumerate the set of all finite paths in $G_\sigma$. Since $G_\sigma$ is strongly connected, we can concatenate them, using connecting paths if needed, into a bi-infinite path in $G_\sigma$ that contains every finite path. Insert interior-return loops between successive paths in both directions, and let $\mathcal T$ be the corresponding axis-regular tiling given by Proposition~\ref{prop:address realization}.

We now show that the $g_t$-orbit of $\mathcal T$ is dense. Let $\mathcal S\in\X_\sigma^\hyp$ and let $K\subset\HH^{d+1}$ be a compact set with $(\mathbf 0,1)$ in its interior. In view of Definition~\ref{def:tiling space}, we can approximate $\mathcal S$ on $K$ as closely as needed by a translation of an expanded tower. Applying an arbitrarily small horizontal translation, we may assume that the lateral tile boundaries of this tower do not meet the $s$-axis. As in the proof of Lemma~\ref{lem:finite address}, a sufficiently long initial segment of the path specified by the tiles meeting the $s$-axis, together with the phase, determines the tower on $K$ to arbitrary precision.
Since every finite path occurs in the vertical address of $\mathcal T$, we can choose $t\in\R$ so that the corresponding segment of the vertical address of $g_t\mathcal T$ and its phase agree with those of the tower, giving the required approximation.
\end{proof}

\subsection{Regular periodic orbits}

Fix a vertex $i\in \mathcal{V}_\sigma$ and a closed path $\gamma$ based at $i$, and let $\xx_\gamma$ be the unique fixed point of $\phi_\gamma$. We call $\gamma$ \emph{regular} if
$\xx_\gamma\in\interior(T_i)$,
and \emph{singular} otherwise. Note that regularity is independent of the choice of
starting vertex along $\gamma$.

\begin{lem}\label{lem:fixed-point exhaustion}
If $\xx_\gamma\in\interior(T_i)$, then
$\cup_{m\geq0}\phi_\gamma^{-m}(T_i)=\R^d$.
\end{lem}

\begin{proof}
Since $\xx_\gamma\in\interior(T_i)$, there is a ball centered at $\xx_\gamma$ and contained in $T_i$. The map $\phi_\gamma^{-1}$ is a dilation about $\xx_\gamma$ of ratio $e^{\ell(\gamma)}>1$, and so the sets $\phi_\gamma^{-m}(T_i)$ exhaust $\R^d$.
\end{proof}

Axis regularity is preserved by the geodesic action. We call a periodic $g_t$-orbit \emph{regular} if it contains an axis-regular tiling, and \emph{singular} otherwise. A closed path in $G_\sigma$ or a periodic $g_t$-orbit is called \emph{primitive} if it is not a repetition of a shorter one.

\begin{prop}\label{prop:regular coding}
There is a period-preserving bijection between primitive regular closed
paths in $G_\sigma$, modulo cyclic permutation, and primitive regular
periodic $g_t$-orbits in $\X_\sigma^\hyp$.
\end{prop}

\begin{proof}
Let $\gamma$ be a regular closed path based at $i$ and set $L=\ell(\gamma)$. Translating $\Pi_i$, we may assume that $\xx_\gamma=\mathbf 0$. Then $g_{-L}\Pi_i$ is the tower below the tile in $\Pi_i$ corresponding to $\gamma$, and so $g_{-L}\Pi_i\subset\Pi_i$. By Lemma~\ref{lem:fixed-point exhaustion}, the nested towers $g_{mL}\Pi_i$ for $m\geq 0$, exhaust $\HH^{d+1}$. Their union belongs to $\X_\sigma^\hyp$, is fixed by $g_L$ and is axis-regular since $\xx_\gamma\in\interior(T_i)$.

Conversely, given a regular periodic orbit of period $L$, choose a tiling for which $(\mathbf 0,1)$ lies on a horizontal tile face. The tiles meeting the $s$-axis between heights $1$ and $e^{-L}$ determine a closed path $\gamma$ of length $L$. By periodicity, if the tower below the face at height $1$ is $h_{-\xx}\Pi_i$, then $\phi_\gamma(\xx)=\xx$. Axis regularity gives $\xx\in\interior(T_i)$, so $\gamma$ is regular. Since $\phi_\gamma$ has a unique fixed point, $\gamma$ determines the tower below the face at height $1$, and by periodicity the entire tiling.
To finish the proof, we note that cyclic permutations of $\gamma$ correspond to choosing different horizontal faces along the $s$-axis of the same periodic orbit, and repetitions of $\gamma$ correspond to multiples of the period.
\end{proof}

\subsection{Dynamical zeta functions and the prime orbit theorem}
We now study the number of primitive periodic geodesic orbits of period at most $T$, as $T\to\infty$. A useful tool in such counting problems is the associated dynamical zeta function, whose analytic properties can be used to obtain asymptotic formulas for the number of orbits.

Let $\mathcal P_\hyp$ denote the set of primitive periodic $g_t$-orbits, and let $\lambda(\tau)$ denote the least positive period of $\tau\in\mathcal P_\hyp$. The dynamical zeta function of the geodesic action is defined by the Euler product
\begin{equation}\label{eq:tiling-zeta}
\zetaHyp(s)=\prod_{\tau\in\mathcal P_\hyp}\bigl(1-e^{-s\lambda(\tau)}\bigr)^{-1},
\end{equation}
whenever the product converges.
While singular periodic $g_t$-orbits can be difficult to describe, Proposition~\ref{prop:regular coding} allows us to study regular periodic $g_t$-orbits by considering closed paths in $G_\sigma$. Let $\mathcal P_G$ denote the set of primitive closed paths in $G_\sigma$, modulo cyclic permutation. The graph zeta function is defined analogously by
\begin{equation}\label{eq:graph-zeta}
\zetaG(s)=\prod_{\gamma\in\mathcal P_G}\bigl(1-e^{-s\ell(\gamma)}\bigr)^{-1}.
\end{equation}
The correspondence therefore gives the following expression for the regular part of the dynamical zeta function, defined by restricting the product in \eqref{eq:tiling-zeta} to regular orbits
\begin{equation}\label{eq:regular zeta correction}
\zeta_{\sigma,\reg}^{\hyp}(s)
=\zetaG(s)\prod_{\gamma\in\mathcal P_G^{\sing}}\bigl(1-e^{-s\ell(\gamma)}\bigr),
\end{equation}
where $\mathcal P_G^{\sing}$ denotes the singular paths in $\mathcal P_G$.

For $s\in\C$, define
\begin{equation}\label{eq:M-function}
\bigl(M_\sigma(s)\bigr)_{ij}
=
\sum_{\substack{\varepsilon\in\mathcal{E}_\sigma\\
\varepsilon:\,i\to j}}
e^{-s\ell(\varepsilon)}
=
\sum_{\substack{T\in\varrho_\sigma(T_i)\\
T\text{ of type }j}}
\alpha_T^s.
\end{equation}
Observe that $M_\sigma(0)=S_\sigma$ and $M_\sigma(d)=V_\sigma$, with $S_\sigma$ and $V_\sigma$ as in Section~\ref{subsec:counting}. In particular, $M_\sigma(d)\mathbf1=\mathbf1$. The following standard determinant identity (\cite[p.~579]{ParryPollicott83}) establishes convergence of \eqref{eq:graph-zeta} and provides a meromorphic continuation of $\zetaG$.

\begin{prop}\label{prop:zeta-determinant}
For $\operatorname{Re}(s)>d$, the product \eqref{eq:graph-zeta} converges absolutely and
\begin{equation}\label{eq:zeta-determinant}
\zetaG(s)=\frac{1}{\det(I-M_\sigma(s))}.
\end{equation}
\end{prop}

\begin{proof}
For $\operatorname{Re}(s)>d$, we establish the identity
\begin{equation}\label{eq:graph zeta series}
\sum_{\gamma\in\mathcal P_G}\sum_{k\geq1}\frac{e^{-ks\ell(\gamma)}}{k}
=\sum_{n\geq1}\frac1n\operatorname{tr}(M_\sigma(s)^n)
=-\log\det(I-M_\sigma(s)).
\end{equation}
Indeed, for real $x>d$, the row sums of $M_\sigma(x)$ are smaller than one, and so its spectral radius satisfies $\rho(M_\sigma(x))<1$. The entrywise inequality $|M_\sigma(s)|\leq M_\sigma(\operatorname{Re}(s))$ gives $\rho(M_\sigma(s))<1$ for $\operatorname{Re}(s)>d$, so the trace series in \eqref{eq:graph zeta series} converges absolutely.

To prove the first equality, note that the $k$th repetition of a primitive closed path $\gamma$ with $m$ edges contributes $m$ terms to $\operatorname{tr}(M_\sigma(s)^{km})$, one for each cyclic permutation of $\gamma$, and each equal to $e^{-ks\ell(\gamma)}$. Convergence of the trace series at $x=\operatorname{Re}(s)$ justifies regrouping the terms. The second equality is the standard trace-determinant identity, and taking exponents on both sides finishes the proof.
\end{proof}

\begin{remark}
The denominator in \eqref{eq:zeta-determinant}, which also occurs in the Laplace transforms of the path-counting functions in \cite{KSS}, has a finite combinatorial expansion. Let $\mathscr C_\sigma$ denote the set of collections of pairwise vertex-disjoint simple closed paths (those with no repeated vertices apart from their initial and terminal vertex) in $G_\sigma$, with each path taken modulo cyclic permutation and with the empty collection included. Then
$$
\det(I-M_\sigma(s))
=
\sum_{\mathcal C\in\mathscr C_\sigma}
(-1)^{|\mathcal C|}
e^{-s\ell(\mathcal C)},
$$
where $\ell(\mathcal C)=\sum_{\gamma\in\mathcal C}\ell(\gamma)$.
The formula follows from the determinant expansion, in which a simple closed path with $m$ edges contributes a sign $(-1)^m(-1)^{m-1}=-1$. In particular, $\det(I-M_\sigma(s))$ is an exponential polynomial that can be read from the simple closed paths in $G_\sigma$, and therefore directly from the substitution rule itself.
\end{remark}

The critical-line analysis of Parry and Pollicott \cite[Proposition~9]{ParryPollicott83}, formulated in the setting of weighted directed graphs in \cite{KSS}, gives the following statement.

\begin{lem}\label{lem:critical-line}
The function $\zetaG$ is holomorphic and nonvanishing on $\operatorname{Re}(s)>d$. It has a simple pole at $s=d$ and extends holomorphically and without zeros across every other point of the line $\operatorname{Re}(s)=d$.
\end{lem}

\begin{proof}
The graph $G_\sigma$ is strongly connected and incommensurable, and $\rho(M_\sigma(d))=\rho(V_\sigma)=1$. Applying \cite[Lemmas~7--8]{KSS} with critical parameter $d$, we see that the determinant in \eqref{eq:zeta-determinant} has a simple zero at $d$ and no other zeros on the critical line.
\end{proof}

We now derive a prime orbit theorem for primitive closed paths in $G_\sigma$. This is a special case of Parry and Pollicott's prime orbit theorem for suspended flows \cite[Theorem~6.9]{ParryPollicott}. For completeness, in Appendix~\ref{app:graph-prime} we give the corresponding Tauberian argument in the notation of the present paper, following their proof closely.

\begin{thm}\label{thm:graph-prime}
Let $\piG(t)=\#\{\gamma\in\mathcal P_G:\ell(\gamma)\leq t\}$.
Then
\begin{equation*}\label{eq:graph-prime}
\piG(t)\sim\frac{e^{dt}}{dt},\qquad\text{as }t\to\infty.
\end{equation*}
\end{thm}

\begin{proof}
Apply Proposition~\ref{prop:appendix POT criterion} with $h=d$, the family $\mathcal P_G$, and $\lambda(\gamma)=\ell(\gamma)$. There are only finitely many paths in $G_\sigma$ of bounded length, since $G_\sigma$ is finite and its edge lengths are positive. The remaining hypotheses follow from Proposition~\ref{prop:zeta-determinant} and Lemma~\ref{lem:critical-line}.
\end{proof}

\begin{prop}\label{prop:singular graph}
Let $\pi_{G_\sigma}^{\sing}(t)=\#\{\gamma\in\mathcal P_G^{\sing}: \ell(\gamma)\leq t\}$. Then
$$
\pi_{G_\sigma}^{\sing}(t)=o\left(\frac{e^{dt}}t\right),\qquad\text{as }t\to\infty.
$$
\end{prop}

\begin{proof}

If $\gamma$ is a singular closed path based at $i$, then the associated fixed point satisfies $\xx_\gamma\in\partial T_i\cap\phi_\gamma(T_i)$ and so the corresponding tile in $\Pi_i$ meets $\partial T_i\times(0,1]$. Let $R_\partial(t)$ denote the total number, summed over all vertices $i$, of paths of length at most $t$ starting at $i$ whose corresponding tile in $\Pi_i$ meets $\partial T_i\times(0,1]$. Since distinct paths determine distinct tiles in $\Pi_i(t)$, by Lemma~\ref{lem:boundary-tiles} we have $R_\partial(t)=o(e^{dt})$.

Now consider a primitive singular closed path $\gamma$ with $t/2<\ell(\gamma)\leq t$. Since the edge lengths are bounded above, $\gamma$ contains at least $ct$ edges for some constant $c>0$. By primitivity, all its cyclic permutations are distinct, and since singularity is preserved under cyclic permutation, each of them is counted by $R_\partial(t)$. It follows that
$$
\pi_{G_\sigma}^{\sing}(t)-\pi_{G_\sigma}^{\sing}(t/2)
\leq \frac{R_\partial(t)}{ct}
=o\left(\frac{e^{dt}}t\right).
$$
By Theorem~\ref{thm:graph-prime}, $\pi_{G_\sigma}^{\sing}(t/2)\leq\piG(t/2)=o(e^{dt}/t)$, completing the proof.
\end{proof}

Recall that $\piReg(t)=\#\{\tau\in\mathcal P_\hyp: \tau \text{ is regular and }\lambda(\tau)\leq t\}$. By Proposition~\ref{prop:regular coding},
$$
\piReg(t)=\piG(t)-\pi_{G_\sigma}^{\sing}(t).
$$ 
Combined with Theorem~\ref{thm:graph-prime} and Proposition~\ref{prop:singular graph}, this proves the first asymptotic formula in Theorem~\ref{thm:intro-geodesic}.

\begin{thm}\label{thm:regular-prime}
For primitive regular periodic $g_t$-orbits,
$$
\piReg(t)\sim\frac{e^{dt}}{dt},\qquad\text{as }t\to\infty.
$$
\end{thm}

\subsection{Interval substitutions}

The estimate in Proposition~\ref{prop:singular graph} concerns singular closed paths in $G_\sigma$, rather than singular periodic geodesic orbits. In general, a closed path does not determine how the surrounding tiles fit together along lateral boundaries. For \emph{interval substitutions}, where $d=1$ and the prototiles are intervals, singular periodic orbits can, however, be described explicitly. The following result completes the proof of Theorem~\ref{thm:intro-geodesic}.

\begin{thm}\label{thm:interval-prime}
Let $\sigma$ be an interval substitution. Then there are only finitely many primitive singular closed paths in $G_\sigma$, modulo cyclic permutation, and only finitely many primitive singular periodic $g_t$-orbits in $\Xhy$. Consequently,
$$
\piHyp(t)=\piG(t)+O(1)\sim\frac{e^t}{t},\qquad\text{as }t\to\infty.
$$
\end{thm}

\begin{proof}
Define maps $L$ and $R$ on the set of prototile types by letting $L(i)$ and $R(i)$ denote the types of the leftmost and rightmost tiles in $\varrho_\sigma(T_i)$, respectively. A singular closed path in $G_\sigma$ is obtained by iterating either $L$ or $R$, depending on which endpoint is fixed. It follows that primitive singular closed paths correspond to cycles of these two maps, of which there are only finitely many.

Let $\mathcal T\in\Xhy$ belong to a singular periodic $g_t$-orbit. Since lateral tile boundaries continue downward through successive descendants, periodicity implies that the entire $s$-axis lies along lateral tile boundaries in $\mathcal T$. The tiles adjacent to the axis have types that follow cycles of $R$ on the left and of $L$ on the right, and the towers below them determine the tilings of the left and right halves of $\HH^2$. These ``half-tilings'' are themselves periodic under $g_t$, with periods $\ell_R$ and $\ell_L$ given by the lengths of the corresponding closed paths.

To control their relative vertical positions, approximate $\mathcal T$ by translations of expanded towers. After horizontal adjustments tending to zero, we can arrange that the boundary converging to the $s$-axis lies exactly on it, and consider the highest point of this boundary in each approximating tower. The two hyperbolic tiles meeting the boundary immediately below this point correspond to adjacent tiles in $\varrho_\sigma(T_i)$ for some $i$. The height of this point tends to infinity, since otherwise a tile crossing the axis would remain in the limit. Passing to a subsequence, we may assume that $i$ and the pair of adjacent tiles in $\varrho_\sigma(T_i)$ are fixed.

The fixed pair determines the eventual cycles on both sides of the boundary and their relative vertical positions. If $\ell_L$ and $\ell_R$ have no common positive multiple, the limit cannot be periodic. Otherwise, sufficiently far below the highest point of the boundary, both sides repeat with a common period. This means that the possible limits of expanded towers are only determined by the expansion parameters modulo this period, and so belong to a single geodesic orbit. Since there are only finitely many adjacent pairs in the substitution patches, there are only finitely many singular periodic $g_t$-orbits. The remaining assertions follow from Proposition~\ref{prop:regular coding} and Theorem~\ref{thm:graph-prime}.
\end{proof}

The analysis in Theorem~\ref{thm:interval-prime} is closely related to Kamae's treatment of separating lines, which he uses to obtain a formula for the dynamical zeta function, see \cite[Lemma~3.4, Theorem~4.1]{KamaeIntroduction}. We give the corresponding formula in our notation.

Let $M_{\sigma,\mathrm L}(s)$ and $M_{\sigma,\mathrm R}(s)$ be obtained from $M_\sigma(s)$, as defined in \eqref{eq:M-function}, by retaining only the contributions of the leftmost and rightmost tiles in each substitution patch, respectively. Primitive singular closed paths in $G_\sigma$ are precisely those obtained by iterating either $L$ or $R$, and these two families are disjoint since the leftmost and rightmost tiles in each substitution patch are distinct. 

A determinant identity as in Proposition~\ref{prop:zeta-determinant} implies that
$$
\prod_{\gamma\in\mathcal P_G^{\sing}}
\bigl(1-e^{-s\ell(\gamma)}\bigr)
=
\det(I-M_{\sigma,\mathrm L}(s))
\det(I-M_{\sigma,\mathrm R}(s)).
$$
Letting $\mathcal P_{\hyp}^{\sing}$ denote the finite set of singular orbits in $\mathcal P_\hyp$, then \eqref{eq:regular zeta correction} becomes
\begin{equation}\label{eq:interval tiling-zeta}
\zetaHyp(s)
=
\frac{\det(I-M_{\sigma,\mathrm L}(s))
      \det(I-M_{\sigma,\mathrm R}(s))}
     {\det(I-M_\sigma(s))}
\prod_{\tau\in\mathcal P_{\hyp}^{\sing}}
\bigl(1-e^{-s\lambda(\tau)}\bigr)^{-1},
\end{equation}
for $\operatorname{Re}(s)>1$. In particular, \eqref{eq:interval tiling-zeta} provides a meromorphic continuation of $\zetaHyp$ to $\mathbb C$. Since the numerator and the finite product in \eqref{eq:interval tiling-zeta} are holomorphic and nonvanishing on $\operatorname{Re}(s)>0$, $\zetaHyp$ has the same critical-line behavior as $\zetaG$. The asymptotic in Theorem~\ref{thm:interval-prime} can therefore be obtained directly by applying Proposition~\ref{prop:appendix POT criterion} to $\zetaHyp$.

\begin{example}
Consider the incommensurable $\alpha$-Kakutani substitution from Section~\ref{subsec:alpha-kakutani},
$$
I\longmapsto \alpha I\sqcup(1-\alpha)I,
\qquad
\frac{\log(1/\alpha)}
         {\log(1/(1-\alpha))}\notin\Q.
$$
Its graph consists of two loops of lengths
$\log(1/\alpha)$ and $\log(1/(1-\alpha))$, and so by \eqref{eq:zeta-determinant}
\begin{equation*}
\zetaG(s)
=
\frac{1}{1-\alpha^s-(1-\alpha)^s}.
\end{equation*}

Every closed path containing both loops is regular, so the only primitive singular closed paths are the two one-edge loops. A singular periodic geodesic orbit would require a common positive multiple of the periods $\log(1/\alpha)$ and $\log(1/(1-\alpha))$ of the two half-tilings, which is excluded by incommensurability. There are therefore no singular periodic geodesic orbits and consequently, \eqref{eq:interval tiling-zeta} reduces to
\begin{equation}\label{eq:alpha-tiling-zeta}
\zetaHyp(s)
=
\frac{(1-\alpha^s)(1-(1-\alpha)^s)}
     {1-\alpha^s-(1-\alpha)^s}.
\end{equation}
This is the one-symbol example considered in \cite[Example~3.5]{KamaeIntroduction}. Since the numerator is nonzero on $\operatorname{Re}(s)>0$, Lemma~\ref{lem:critical-line} and Proposition~\ref{prop:appendix POT criterion} give $\piHyp(t)\sim e^t/t$.
\end{example}

\subsection{Measure-theoretic geodesic dynamics}

Let $\mu$ be the unique horospherically invariant probability measure, which by Corollary~\ref{cor:mu geodesic-invariant} is also invariant under the geodesic action, and let $h_\mu(T)$ denote the measure-theoretic entropy of a measure-preserving map $T$, see \cite[Chapter~4]{Walters}. A measure-preserving flow $(g_t)_{t\in\R}$ is \emph{strongly mixing} if
$$
\mu(A\cap g_{-t}B)
\longrightarrow
\mu(A)\mu(B),
\qquad\text{as }|t|\to\infty,
$$
for all Borel sets $A,B$. It is \emph{topologically mixing} if, for every pair of nonempty open sets $U,V$, one has $g_tU\cap V\neq\varnothing$ for all sufficiently large $t$.

\begin{thm}\label{thm:geodesic entropy-mixing}
The geodesic action is strongly mixing with respect to $\mu$, and
$$
h_\mu(g_t)=d|t|
$$
for every $t\in\R$. In particular, it is topologically mixing.
\end{thm}

\begin{proof}
First, we note that $\mu$-almost every tiling is axis-regular. Indeed, for a fixed tiling, the set of horizontal translations for which the $s$-axis meets a lateral tile boundary is contained in a countable union of Euclidean tile boundaries and therefore has Lebesgue measure zero. Horospherical invariance and Fubini's theorem give the claim.

To describe the distribution at successive crossings of horizontal tile faces, fix $\delta>0$ smaller than the minimal edge length in $G_\sigma$. To each Borel set of axis-regular tilings for which $(\mathbf 0,1)$ lies on a horizontal tile face, we assign the normalized $\mu$-measure of the union of orbit segments of length $\delta$ immediately preceding the tilings in that set. For tilings whose next edge is $\varepsilon$, the next crossing is reached by applying $g_{\ell(\varepsilon)}$. Invariance of $\mu$ under these maps implies that the induced measure is invariant under passing from one crossing to the next.

As in the study of volume frequencies of tile types in Kakutani partitions \cite{SmilanskyUD,SmilanskyStatistics}, we assign the probability $\vol(T)=\alpha_T^d$ to the edge corresponding to $T\in\varrho_\sigma(T_i)$ in $G_\sigma$. By Lemma~\ref{lem:cylinder measure}, the distribution of horizontal placements of the tiles met during the above orbit segments is proportional to Euclidean volume for each tile class and vertical placement. Consequently, under the induced measure, conditional on the prototile type $i$, the position of the axis in $T_i$ is uniformly distributed. Rescaling the selected tile to its prototile preserves uniformity, so these probabilities govern successive choices of edges in the vertical address. We therefore obtain a stationary Markov chain on the edges of $G_\sigma$, with transition matrix $V_\sigma$ on prototile types and stationary type distribution $\mathbf v$, the volume matrix and its normalized left Perron-Frobenius eigenvector described in Section~\ref{subsec:counting}.

By irreducibility, a fixed interior-return loop occurs arbitrarily far in both directions in almost every vertical address. By Proposition~\ref{prop:address realization} and Lemma~\ref{lem:finite address}, such an address, together with a phase, determines the tiling uniquely. Up to a null set, the geodesic action is therefore the suspension of the Markov chain, with return times given by the edge lengths, see \cite[Chapter~6]{ParryPollicott}.

The entropy per step of the Markov chain is
$$
-\sum_i v_i
\sum_{T\in\varrho_\sigma(T_i)}
\alpha_T^d\log(\alpha_T^d)
=
\mathbf v^TH_\sigma\mathbf 1,
$$
while the mean return time is
\begin{equation}\label{eq:mean return time}
    \sum_i v_i
\sum_{T\in\varrho_\sigma(T_i)}
\alpha_T^d\log(1/\alpha_T)
=
\frac1d\,\mathbf v^TH_\sigma\mathbf 1.
\end{equation}
Note that by \eqref{eq:hyperbolic tile measures}, the mean return time \eqref{eq:mean return time} is precisely $\sum_r m_1(r)$ as defined in Proposition \ref{prop:frequencies as measures}. Moreover, the distribution of the type of the tile containing $(\mathbf 0,1)$ with respect to $\mu$ is given by the second line of \eqref{eq:frequencies}. By Abramov's formula for suspension flows \cite[Chapter~6]{ParryPollicott}, $h_\mu(g_1)$ is the ratio of these two quantities, giving $h_\mu(g_1)=d$. Since the entropy of a measure-preserving flow scales linearly with time, we have $h_\mu(g_t)=d|t|$.

    To prove strong mixing, we apply a standard horospherical averaging argument, as in \cite[Theorem~3.15]{McMullenErgodic}. Let $f_1,f_2\in C(\X_\sigma^\hyp)$ and fix $\varepsilon>0$. Uniform continuity allows us to choose a ball $B\subset\R^d$ about the origin such that $|f_1(h_\yy\mathcal T)-f_1(\mathcal T)|<\varepsilon$ for every $\yy\in B$ and $\mathcal T\in\X_\sigma^\hyp$. Horospherical invariance of $\mu$ implies that
    $$
    \int f_1(\mathcal T)f_2(g_t\mathcal T)\,d\mu(\mathcal T)
    =
    \frac{1}{\vol(B)}
    \int_B\int
    f_1(h_\yy\mathcal T)f_2(g_th_\yy\mathcal T)
    \,d\mu(\mathcal T)\,d\yy.
    $$
    Replacing $f_1(h_\yy\mathcal T)$ by $f_1(\mathcal T)$ introduces an error bounded by $\varepsilon\|f_2\|_\infty$. Changing variables $\zz=e^t\yy$ and the relation \eqref{eq:affine relation} imply that the remaining horospherical average of $f_2$ is
    \begin{equation}\label{eq:strong_mixing_f2}
        \frac{1}{\vol(e^tB)}
    \int_{e^tB}f_2(h_\zz g_t\mathcal T)\,d\zz.
    \end{equation}
    By unique ergodicity of the horospherical action, \eqref{eq:strong_mixing_f2} converges uniformly in $\mathcal T$ to $\int f_2\,d\mu$ as $t\to\infty$. Since $\varepsilon$ is arbitrary,
    $$
    \int f_1(\mathcal T)f_2(g_t\mathcal T)\,d\mu(\mathcal T)
    \longrightarrow
    \int f_1\,d\mu\int f_2\,d\mu,
    \qquad\text{as }t\to\infty.
    $$
    The invariance of $\mu$ implies that the same limit holds as $t\to-\infty$, and since continuous functions are dense in $L^2(\mu)$, we deduce strong mixing.
    
    Finally, as $\mu$ has full support, strong mixing gives $\mu(U\cap g_{-t}V)\to\mu(U)\mu(V)>0$ for any nonempty open sets $U,V\subseteq\X_\sigma^\hyp$. It follows that $g_tU\cap V\neq\varnothing$ for all sufficiently large $t$, proving topological mixing.
\end{proof}

\begin{remark}
When $d=1$, the formula $h_\mu(g_t)=|t|$ agrees with the entropy formula for the multiplicative action in the corresponding numeration systems \cite{KamaeNumeration}, where multiplication by $\lambda=e^t$ has entropy $|\log\lambda|$.
\end{remark}

Recall that weak and strong mixing pass to factors. Combining Proposition~\ref{prop:section relations} with Proposition~\ref{prop:horospherical-weak-mixing} and Theorem~\ref{thm:geodesic entropy-mixing}, we obtain the following consequence for the uniquely ergodic Euclidean multiscale tiling system $\X_\sigma$.

\begin{cor}\label{cor:euclidean-measure-dynamics}
Let $\bar\mu$ be the unique translation-invariant probability measure on $\X_\sigma$. Then $\bar\mu=\mathcal M_*\mu$ and the Euclidean translation action is weakly mixing with respect to $\bar\mu$. Moreover, the substitution semi-flow $(F_t)_{t\geq0}$ is strongly mixing with respect to $\bar\mu$ and $h_{\bar\mu}(F_t)=dt$ for all $t\geq0$.
\end{cor}

For the entropy formula, fix $t>0$. The sequence $(\mathcal M(g_{-mt}\mathcal T))_{m\geq0}$ determines the horizontal sections of $\mathcal T$ at heights $e^{mt}$, and each such section determines the towers below the tiles it meets. Since the hyperbolic heights of tiles are uniformly bounded, these towers determine the entire tiling. In view of Proposition~\ref{prop:section relations}, the geodesic flow $g_t$ is therefore the natural extension of $F_t$. Since a measure-preserving transformation and its natural extension have the same entropy \cite[Theorem~9.9]{RokhlinEntropy}, we have $h_{\bar\mu}(F_t)=h_\mu(g_t)=dt$.

\appendix

\section{A Tauberian argument for prime orbit counting}
\label{app:graph-prime}

For completeness, we include the counting argument used in Theorem~\ref{thm:graph-prime}. The proof follows Parry and Pollicott \cite{ParryPollicott}, with the notation adapted to the present paper. 

\begin{prop}\label{prop:appendix POT criterion}
Let $\mathcal P$ be a countable family with positive lengths $\lambda(\tau)$ such that
\begin{equation}\label{eq:Appendix POT pi}
    \pi(t)=\#\{\tau\in\mathcal P:\lambda(\tau)\leq t\}<\infty
\end{equation}
for every $t>0$. Suppose that, for some $h>0$, the product
\begin{equation}\label{eq:Appendix POT zeta}
    \zeta(s)=\prod_{\tau\in\mathcal P}\bigl(1-e^{-s\lambda(\tau)}\bigr)^{-1}
\end{equation}
converges absolutely on $\operatorname{Re}(s)>h$. Suppose also that $\zeta$ has a simple pole at $h$ and extends holomorphically and without zeros across every other point of $\operatorname{Re}(s)=h$. Then
$$
\pi(t)\sim\frac{e^{ht}}{ht},\qquad\text{as }t\to\infty.
$$
\end{prop}

\begin{proof}
For every real $r>h$, the definitions in \eqref{eq:Appendix POT zeta} and \eqref{eq:Appendix POT pi} directly imply
$$
\log\zeta(r)\geq 
\sum_{\tau\in\mathcal P}e^{-r\lambda(\tau)}\geq e^{-rt}\pi(t).
$$
It follows that 
\begin{equation}\label{eq:Appendix exponential bound}
    \pi(t)=O(e^{rt}),
\end{equation}
with the implied constant depending on $r$.

To use the analytic information about $\zeta$, we introduce the weighted counting function
$$
S(t)=\sum_{\substack{\tau\in\mathcal P\\\lambda(\tau)\leq t}}
\left\lfloor\frac{t}{\lambda(\tau)}\right\rfloor\lambda(\tau).
$$
The function $S$ is nonnegative and nondecreasing, with each $\tau\in\mathcal P$ contributing a jump of size $\lambda(\tau)$ at every positive integer multiple of $\lambda(\tau)$. The product \eqref{eq:Appendix POT zeta} defining $\zeta$ converges absolutely, justifying logarithmic differentiation for $\operatorname{Re}(s)>h$. We get
\begin{equation}\label{eq:Appendix log derivative}
    -\frac{\zeta'(s)}{\zeta(s)}
=\sum_{\tau\in\mathcal P}\sum_{k\geq1}\lambda(\tau)e^{-ks\lambda(\tau)}
=\int_0^\infty e^{-st}\,dS(t),
\end{equation}
where the integral is Riemann--Stieltjes. By \eqref{eq:Appendix exponential bound} and since $S(t)\leq t\pi(t)$, we get $S(t)e^{-st}=o(1)$, and integrating \eqref{eq:Appendix log derivative} by parts, implies
$$
\mathcal L\{S\}(s)=\int_0^\infty S(t)e^{-st}\,dt
=-\frac1s\frac{\zeta'(s)}{\zeta(s)}.
$$

Since $\zeta$ has a simple pole at $h$, its negative logarithmic derivative $-\zeta'/\zeta$ has a simple pole at $h$ with residue $1$. By the assumptions on $\zeta$, it extends holomorphically across every other point of $\operatorname{Re}(s)=h$. It follows that
$$
\mathcal L\{S\}(s)-\frac1{h(s-h)}
$$
extends continuously to the line $\operatorname{Re}(s)=h$. The Wiener--Ikehara theorem \cite[Theorem~8.6]{MontgomeryVaughan} therefore gives
\begin{equation}\label{eq:weighted-count-asymptotic}
S(t)\sim\frac{e^{ht}}h.
\end{equation}

Fix $0<a<1$. Each element $\tau\in\mathcal P$ with length $at<\lambda(\tau)\leq t$ contributes at least $at$ to $S(t)$. Together with the inequality $S(t)\leq t\pi(t)$, we get
\begin{equation}\label{eq; Appendix pi S ineq}
   \frac{S(t)}t\leq\pi(t)\leq\pi(at)+\frac{S(t)}{at}. 
\end{equation}
Choosing $h<r<h/a$ in \eqref{eq:Appendix exponential bound} gives $\pi(at)=O(e^{rat})=o\left(e^{ht}/t\right)$, and so combined with  \eqref{eq:weighted-count-asymptotic} and \eqref{eq; Appendix pi S ineq} we deduce that
$$
1\leq\liminf_{t\to\infty}\frac{ht\pi(t)}{e^{ht}}
\leq\limsup_{t\to\infty}\frac{ht\pi(t)}{e^{ht}}
\leq\frac1a.
$$
Letting $a\uparrow1$ completes the proof.
\end{proof}

\section*{Acknowledgements}
We warmly thank Samuel Petite for suggesting that we turn scales into heights and explore hyperbolic liftings of our Euclidean tilings, and Shigeki Akiyama for drawing our attention to Teturo Kamae's work on numeration systems. We are also grateful to Zemer Kosloff and Donald Robertson for many valuable discussions. 

The main results of this paper have been established and announced long before the ascendance of LLM. To finalize the paper, the authors used ChatGPT (OpenAI) for language editing and for assistance in streamlining arguments in earlier drafts and improving the clarity of the manuscript. All mathematical content was developed and verified by the authors.

\bibliographystyle{amsalpha}
\bibliography{bib}

\end{document}